\documentclass[11pt,reqno]{amsart}
\usepackage[T1]{fontenc}
\usepackage{newtxtext}
\usepackage{microtype}
\usepackage[letterpaper,margin=1in]{geometry}
\usepackage{amsmath,amssymb,mathtools}
\usepackage[varvw]{newtxmath}
\usepackage{booktabs,array,needspace}
\usepackage{tikz}
\usepackage{xurl}
\usepackage[colorlinks=true,linkcolor=blue!45!black,citecolor=blue!45!black,
urlcolor=blue!45!black,bookmarksnumbered=true]{hyperref}
\numberwithin{equation}{section}
\newtheorem{theorem}{Theorem}[section]
\newtheorem{lemma}[theorem]{Lemma}
\newtheorem{proposition}[theorem]{Proposition}
\newtheorem{corollary}[theorem]{Corollary}
\theoremstyle{definition}

\theoremstyle{remark}
\newtheorem{remark}[theorem]{Remark}
\DeclareMathOperator{\cp}{cp}
\title[Clique partitions of complementary graphs]{Bounds for clique partitions of complementary graphs}
\author{Akbar Davoodi}
\date{}
\subjclass[2020]{05C35, 05C70, 05C15}
\keywords{Clique partition, complementary graphs, Nordhaus--Gaddum inequality,
	fractional decomposition, monochromatic packing}
\begin{document}
	
	\begin{abstract} 
		Let $\cp(G)$ be the least number of cliques whose edge sets partition the edges of $G$. Among graphs on $n$ vertices, let $P(n)$ and $S(n)$ be the largest product and the largest sum, respectively, of $\cp(G)$ and $\cp(\overline G)$. We prove that $P(n)/n^4$ converges and that
		\[
		\frac1{49}\le\lim_{n\to\infty}\frac{P(n)}{n^4}<0.02477162,
		\qquad
		\frac27\le\lim_{n\to\infty}\frac{S(n)}{n^2}<0.31478.
		\]
		These estimates improve the lower and upper bounds for both limits obtained from the work of Rohatgi, Urschel and Wellens. For the lower bounds we use a five-cycle construction and give minimum clique partitions for a family of graphs. In particular, for every positive multiple $n$ of $28$ we obtain a self-complementary graph whose clique partition number is $n(n+2)/7$. For the upper bounds we compare the two edge weights on each induced path of length two in an optimal dual solution. We also give a bound for the product that depends on the edge density.
	\end{abstract}
	\maketitle
	
	\section{Introduction}
	
	A balanced complete bipartite graph on $n$ vertices has $\lfloor n^2/4\rfloor$ edges, and each must stand alone in a partition into cliques. Its complement, however, requires at most two cliques. What happens if we want both graphs to require many cliques?
	
	A \emph{clique partition} of a finite simple graph $G$ is a family of cliques whose edge sets partition $E(G)$. The cliques may share vertices. We write $\cp(G)$ for the minimum size of such a partition, with $\cp(G)=0$ when $G$ has no edges. The balanced complete bipartite example is extremal for a single graph. Indeed, Erd\H{o}s, Goodman and P\'osa~\cite[Theorem~4]{erdos1966representation} proved that $\cp(G)\le\lfloor n^2/4\rfloor$ for every graph on $n$ vertices, even if only edges and triangles are allowed. One may discard isolated vertices before applying their theorem. If at most two vertices remain, the bound is immediate.
	
	Nordhaus and Gaddum~\cite{nordhaus1956complementary} studied the sum and product of the chromatic numbers of complementary graphs. Their work led to a family of inequalities surveyed by Aouchiche and Hansen~\cite{aouchiche2013survey}. For clique partitions, de Caen et al.~\cite{decaen1986extremal} studied the two extremal functions
	\[
	P(n)=\max_{|V(G)|=n}\cp(G)\cp(\overline G),\qquad
	S(n)=\max_{|V(G)|=n}\big(\cp(G)+\cp(\overline G)\big).
	\]
	Equivalently, color the edges of $K_n$ red and blue and take $G$ to be the red graph. A minimum partition in each color gives the two numbers whose sum and product we wish to maximize. For a fixed sum, the product is largest when the numbers are as close as possible. This observation will guide the choice of our examples.
	
	\subsection{Previous bounds and the limiting constants}
	In 1986, de Caen and his coauthors~\cite[Theorems~3--5]{decaen1986extremal} gave asymptotic lower and upper bounds of $39/2000$ and $169/3600$, respectively, for $P(n)/n^4$.\footnote{Theorem~5 of~\cite{decaen1986extremal} and its proof give $39/2000$. The introduction of that paper prints $29/2000$.} They also proposed $7/25$ as the limit of $S(n)/n^2$.
	
	The upper bounds for the two problems are closely linked by $P(n)\le S(n)^2/4$. Bujt\'as, Davoodi, Gy\H{o}ri and Tuza~\cite[Remark~15]{bujtas2020clique} used this inequality after improving the asymptotic upper bound for $S(n)/n^2$ to $811/2352$. A further improvement follows from a theorem of Gruslys and Letzter~\cite[Theorem~1.2]{GL}. They proved that every red and blue coloring of $K_n$ contains at least $n^2/12-o(n^2)$ edge disjoint monochromatic triangles. Each triangle replaces three single edges by one clique, so $S(n)\le(1/3+o(1))n^2$.
	
	Rohatgi, Urschel and Wellens~\cite[Theorems~4, 5 and 18]{R4} proved that $S(n)/n^2$ converges and that its limit is at most $0.3186$. They constructed self-complementary graphs $G$ with $\cp(G)\ge(23/164+o(1))n^2$. Since $2\cdot23/164>7/25$, these graphs disprove the proposed value for the sum. Their construction~\cite[Section~3.1]{R4} allows four parts of order $32k$ and a self-complementary core of order $36k$. This gives examples on $164k$ vertices. Adding fewer than $164$ vertices preserves both lower bounds, since a partition restricts to every induced subgraph. Thus the same asymptotic bounds hold for all orders.
	
	For the normalized product, their construction gives the lower bound $(23/164)^2$, while their bound on the sum gives the upper bound $0.3186^2/4$. Our first theorem shows that the normalized product has a limit and improves both ends of each interval.
	
	\begin{theorem}\label{thm:limits}
		Both limits below exist and satisfy
		\begin{align*}
			\frac1{49}\ \le\ \pi&:=\lim_{n\to\infty}\frac{P(n)}{n^4}
			\ <\ 0.02477162,\\
			\frac27\ \le\ \sigma&:=\lim_{n\to\infty}\frac{S(n)}{n^2}
			\ <\ 0.31478 .
		\end{align*}
	\end{theorem}
	
	The table gives the two pairs of bounds, with decimal endpoints rounded outwards.
	\begin{center}
		\renewcommand{\arraystretch}{1.13}
		\begin{tabular}{@{}lcc@{}}
			\toprule
			& Product $\pi$ & Sum $\sigma$\\
			\midrule
			From~\cite{R4} & $[0.01966835,0.02537649]$ & $[0.28048780,0.31860000]$\\
			Theorem~\ref{thm:limits} & $[0.02040816,0.02477162]$ & $[0.28571428,0.31478000]$\\
			\bottomrule
		\end{tabular}
	\end{center}
	To prove convergence, we first pass to fractional clique partitions in Section~\ref{sec:preliminaries}. For the sum it suffices to average over all ways of deleting one vertex. For the product we must also bound the covariance of the two partition numbers after deletion. The resulting errors form a convergent series. Combining this argument with a construction that replaces each vertex by a clique, we show that the normalized fractional maxima on $n$ vertices differ from $\pi$ and $\sigma$ by $O(1/n)$ (Corollary~\ref{cor:finite-limits}).
	
	\subsection{Two arrangements on a pentagon}
	The lower bounds of de Caen et al.~\cite[Figure~2]{decaen1986extremal} and Rohatgi, Urschel and Wellens~\cite[Section~3.1, Figure~1]{R4} use five parts arranged on a cycle. Each pair of consecutive parts is completely joined, and there are no other edges between parts. Two parts are cliques $C_1,C_2$, two are independent sets $I_1,I_2$, and the remaining part, called the \emph{core}, induces a graph $Q$. In the earlier partition constructions the cyclic order is $Q,I_1,C_1,C_2,I_2$. In particular, the two cliques are adjacent.
	
	We use the cyclic order $Q,C_1,I_1,I_2,C_2$. Thus the core is joined to both cliques, and the two independent sets are joined to each other. When the four parts outside the core each have order $\ell$, we write $T_\ell(Q)$ for the resulting graph and call these four parts the \emph{peripheral parts}.
	
	This arrangement also occurs in the literature on self-complementary graphs. Farrugia~\cite[Sections~1.19 and~3.42]{Farrugia1999} records the example $T_\ell(K_1)$ of Ruiz~\cite{Ruiz1984}. More generally, for self-complementary $Q$, the graph $T_\ell(Q)$ is an instance of a construction of Ruiz~\cite{Ruiz1980} described in~\cite[Section~1.26]{Farrugia1999}. Allowing arbitrary graphs inside all five nonempty parts gives the pentagon blow-ups studied by Gruslys and Letzter~\cite[Example~2.4 and Section~7]{GL} in connection with monochromatic triangle packings.
	
	The key observation for clique partitions is that no triangle contains an edge between $I_1$ and $I_2$. Each such edge must therefore stand alone. The same holds in the complement for the edges between $C_1$ and $C_2$. To the remaining edges in each color we apply a signed form of a cut inequality of Erd\H{o}s, Faudree and Ordman~\cite[Lemmas~3 and~4]{EFO}.
	
	The sum of the two lower bounds depends only on the five part sizes. Once these sizes are fixed, adding an edge to the core decreases the red bound by two and increases the blue bound by two. We can thus choose the sizes to maximize the sum and then choose the number of edges in $Q$ to balance the bounds.
	
	The same construction raises a structural question. Must graphs with a product close to $n^4/49$ resemble the pentagon? A companion paper~\cite{StabilityPaper} gives an affirmative answer under a condition on fractional dual weights. The bounds we prove here are independent of that condition.
	
	With four peripheral parts of equal order $\ell$, the best ratio $m/\ell$ for the leading term of this sum is $2/3$, where $m=|V(Q)|$. The corresponding ratio in the construction of Rohatgi, Urschel and Wellens~\cite[Section~3.1]{R4} is $9/8$. Thus we give about one seventh of the vertices to the core and divide the rest as evenly as possible among the four peripheral parts. More precisely, for $n\ge5$ let
	\begin{equation}\label{eq:rounded-sizes}
		m=\left\lfloor\frac{n+4}{7}\right\rfloor,\qquad
		h=\left\lfloor\frac{n-m}{4}\right\rfloor,\qquad
		r=n-m-4h
	\end{equation}
	and take a core of order $m$, with $r$ peripheral parts of order $h+1$ and the remaining $4-r$ of order $h$. The two lower bounds then have sum
	\[
	L(n)=\binom n2-2\left((4-r)\binom h2+r\binom{h+1}2\right)-3\binom m2 .
	\]
	\begin{theorem}\label{thm:lower-main}
		For every $n\ge5$ there is a graph $G$ of order $n$ with $\cp(G)\ge a$ and $\cp(\overline G)\ge b$ for some nonnegative integers $a,b$ satisfying $a+b=L(n)$ and $|a-b|\le2$. In particular,
		\[
		S(n)\ge L(n),\qquad
		P(n)\ge \frac{L(n)^2}{4}-1
		\ge\left(\frac{n(n+2)}7-\frac9{14}\right)^2-1.
		\]
	\end{theorem}
	
	How many cliques do the graphs in Theorem~\ref{thm:lower-main} actually require? For all sufficiently large $n$, Proposition~\ref{prop:attain} shows that we can choose $G$ in that theorem with $\cp(G)=a$ and $\cp(\overline G)=b$. When the four peripheral parts have the same order, we can construct minimum partitions for every core in the following range. We write $e(Q)$ for the number of edges of $Q$.
	
	\begin{theorem}\label{thm:exact-main}
		Let $t\ge1$ be an integer. For every graph $Q$ of order $m\le2t$ and every $\ell\ge3t$,
		\[
		\cp(T_\ell(Q))=W(Q):=2m\ell+2\ell^2+\ell-2e(Q).
		\]
		The same formula with $Q$ replaced by $\overline Q$ gives the partition number of the complement. In particular, for $G_t=T_{3t}(K_{t,t})$,
		\[
		\cp(G_t)=28t^2+3t,\qquad
		\cp(\overline{G_t})=28t^2+5t .
		\]
		For every positive integer $u$ there is a self-complementary graph $G$ of order $n=28u$ with $\cp(G)=n(n+2)/7$.
	\end{theorem}
	
	\subsection{A quadratic upper bound}
	For an upper bound we must find small partitions in the two colors of an arbitrary coloring. We first allow a clique to be used with a nonnegative weight, requiring the weights of the cliques through each edge to sum to one. Write $q_j(G)$ for the least total weight of such a fractional partition using cliques of order at most $j$. For $j=5$ we prove
	\begin{equation}\label{eq:intro-ellipse}
		\big(e(G)+q_5(G)\big)^2+
		\big(e(\overline G)+q_5(\overline G)\big)^2\le\frac{n^2(n^2-1)}3.
	\end{equation}
	To prove \eqref{eq:intro-ellipse}, we count triangles in each color and average their contributions over the copies of $K_4$ and $K_5$ that contain them. A triangle may lie in few larger cliques. We then use the walks of length two that arise when an extension fails. Each such walk can arise in several ways, so we must control how often we count it.
	
	The resulting estimate also improves the leading coefficient on the right of \eqref{eq:intro-ellipse} to $(\gamma+1/2)^2/2$, where
	\begin{equation}\label{eq:intro-gamma}
		\kappa=\frac{850411}{37171200},\qquad
		\gamma=\frac12-\frac{10}{11}
		\left(1-\sqrt{\frac{761}{1200}-\frac{11\kappa}{28800}}\right)
		<0.314855 .
	\end{equation}
	The constant $\kappa$ comes from a lower bound on the proportion of monochromatic copies of $K_4$ (Lemma~\ref{lem:multiplicity}). Corollary~\ref{cor:density} gives a bound for the product that decreases as the edge densities of the two colors move apart.
	
	For the sharper bound in Theorem~\ref{thm:limits}, we allow cliques of all orders. We show in Section~\ref{sec:unrestricted} that a large value of the sum would force the two edge weights on most induced paths of length two to be close. We then count these paths in the neighborhoods of individual vertices. The number of edges of weight one forces a larger total variation than the quadratic inequality permits.
	
	\subsection{Related covering problems}
	A clique cover may use an edge more than once. This change affects even the leading term of the complementary sum. Lov\'asz~\cite{lovasz1968coverings} bounded the number of cliques needed to cover a graph in terms of its missing edges. For a graph and its complement, Pyber~\cite{pyber1986clique} showed that the largest sum of the two cover numbers is $\lfloor n^2/4\rfloor+2$ for all sufficiently large $n$. If only edges and triangles are allowed, the corresponding maximum is $(1/3+o(1))n^2$ by Bujt\'as et al.~\cite[Theorem~10]{bujtas2025covering}.
	
	One can also count the total number of vertex occurrences in the cliques. This gives the sigma clique cover number~\cite{davoodi2016edge,davoodi2020clique} or, when each edge occurs exactly once, the sigma clique partition number. The latter is closely related to pairwise balanced designs~\cite{davoodi2016pairwise}, since combining the two partitions gives a family of sets in which each pair of vertices occurs exactly once. Zhang~\cite{zhang2026decompositions} studied the related cost in which a clique of order $j$ contributes $j-1$.
	
	A third way to measure a cover is to count the cliques through each vertex and take the largest of these numbers. Minimizing this maximum over all covers gives the local clique cover number. It has been studied for claw-free graphs~\cite{javadi2016local,bujtas2020clique}. Davoodi~\cite{davoodi2026local} showed that the local clique cover number and the chromatic number of an $n$-vertex graph sum to at most $n+1$.
	
	We return to the requirement that every edge occur exactly once. This condition is particularly useful in the fractional problem, where it allows us to assign negative weights to edges.
	
	\section{Fractional partitions and edge weights}\label{sec:preliminaries}
	
	Suppose we assign weights to the edges of a graph so that every clique has total weight at most one. Summing over any clique partition shows that its size is at least the total edge weight. For an upper bound we can start with one clique per edge and ask how many cliques we can save by grouping edges into larger cliques. Fractional partitions connect these two ideas through linear programming duality.
	
	We write $e(G)$ for the number of edges of $G$ and $u_+=\max\{u,0\}$ for the positive part of a real number $u$. Unless stated otherwise, every clique has at least two vertices.
	
	\subsection{From partitions to packings}
	Replacing the $\binom j2$ individual edges of a $j$-clique by the clique itself saves $\binom j2-1$ members of the partition. For an edge disjoint family $\mathcal F$ of cliques of order at least three, put
	\[
	\operatorname{sav}(\mathcal F)
	=\sum_{K\in\mathcal F}\left(\binom{|V(K)|}{2}-1\right),
	\qquad s(G)=\max_{\mathcal F}\operatorname{sav}(\mathcal F).
	\]
	Then
	\begin{equation}\label{eq:savings-identity}
		\cp(G)=e(G)-s(G).
	\end{equation}
	Indeed, adding each uncovered edge to $\mathcal F$ as a single clique gives a partition of size $e(G)-\operatorname{sav}(\mathcal F)$. Every partition arises this way, as we see by removing its copies of $K_2$.
	
	Let $\mathcal K_r(G)$ be the set of cliques of $G$ of orders $2,\ldots,r$, and let $\mathcal K(G)$ be the set of all cliques of $G$. In a fractional partition, the weight of a clique records the fraction of each of its edges that it covers. For $r\ge2$, we define
	\begin{equation}\label{eq:fractional-primal}
		\begin{aligned}
			q_r(G)=\min\quad &\sum_{K\in\mathcal K_r(G)}z_K,\\
			\text{subject to}\quad
			&\sum_{K\in\mathcal K_r(G):\,e\in E(K)}z_K=1
			&&(e\in E(G)),\\
			&z_K\ge0 &&(K\in\mathcal K_r(G)).
		\end{aligned}
	\end{equation}
	Allowing all cliques in $\mathcal K(G)$ gives $q(G)$. Requiring $z_K\in\{0,1\}$ in the two problems gives $\cp_r(G)$ and $\cp(G)$, respectively. In particular,
	\[
	q(G)\le q_r(G)\le\cp_r(G),\qquad
	q(G)\le\cp(G)\le\cp_r(G).
	\]
	Assigning weight one to each single edge gives a feasible solution, and each variable is at most one. By linear programming duality,
	\begin{equation}\label{eq:fractional-dual}
		\begin{aligned}
			q_r(G)=\max\quad &\sum_{e\in E(G)}w_e,\\
			\text{subject to}\quad
			&\sum_{e\in E(K)}w_e\le1 &&(K\in\mathcal K_r(G)),\\
			&w_e\in\mathbb R &&(e\in E(G)).
		\end{aligned}
	\end{equation}
	Since each edge constraint in \eqref{eq:fractional-primal} is an equality, the dual edge weights may be negative. This freedom is essential in the pentagon construction. To obtain the dual for $q(G)$ we impose the inequality in \eqref{eq:fractional-dual} on every clique. The sum of any such edge weights is then a lower bound for both $q(G)$ and $\cp(G)$.
	
	We can also count the savings in a fractional partition. Assign nonnegative weights $z_K$ to cliques of orders $3,\ldots,r$ so that the total weight through each edge, called its \emph{load}, is at most one. Let $\phi_r(G)$ be the maximum of $\sum_K z_K\bigl(\binom{|V(K)|}{2}-1\bigr)$ over these fractional packings. As in \eqref{eq:savings-identity},
	\begin{equation}\label{eq:fractional-savings}
		\phi_r(G)=e(G)-q_r(G).
	\end{equation}
	To complete a fractional packing to a partition, give each single edge the weight still needed to bring its total to one. Conversely, removing the single edges from a fractional partition leaves a packing whose savings equal $e(G)$ minus the cost of the partition.
	
	\subsection{From fractional to integral partitions}
	For each fixed $r$, the difference between $\cp_r(G)$ and $q_r(G)$ is $o(n^2)$, uniformly over all graphs of order $n$. We recall the packing results that give this estimate. For a fixed finite family $\mathcal F$ of graphs with at least one edge and no isolated vertices, let $\nu_{\mathcal F}(G)$ be the maximum number of edge disjoint copies of members of $\mathcal F$ in $G$. Let $\nu_{\mathcal F}^{*}(G)$ be the maximum total mass of such copies when each edge has load at most one. Haxell and R\"odl~\cite{haxell2001integer} proved that the two quantities differ by $o(n^2)$ when $\mathcal F$ consists of one fixed graph. Yuster~\cite{yuster2005integer} extended this to fixed families. More precisely, for every $\varepsilon>0$ there is an $N=N(\mathcal F,\varepsilon)$ such that every graph $G$ on $n\ge N$ vertices satisfies
	\[
	0\le \nu_{\mathcal F}^{*}(G)-\nu_{\mathcal F}(G)
	\le\varepsilon n^2.
	\]
	The estimate holds without any assumption on the density or minimum degree of $G$.
	
	For $r=3$ each triangle saves two cliques, so the result of Haxell and R\"odl suffices. For larger $r$ the savings depend on the order of the clique. We use the weighted extension of Yuster's theorem recorded by Rohatgi, Urschel and Wellens~\cite[Section~3.2.1]{R4}. Write $s_r(G)$ for the maximum savings from edge disjoint cliques of orders $3,\ldots,r$.
	
	\begin{theorem}[Rohatgi--Urschel--Wellens, {\cite[Theorem~16]{R4}}]\label{thm:transfer} For every fixed integer $r\ge3$, there is a nonnegative function $\eta_r(n)$ tending to zero such that every $n$-vertex graph $G$ satisfies
		\[
		0\le\phi_r(G)-s_r(G)\le\eta_r(n)n^2.
		\]
		Consequently,
		\[
		\cp(G)\le\cp_r(G)\le q_r(G)+\eta_r(n)n^2.
		\]
	\end{theorem}
	
	\begin{proof}[Deduction of the partition bound]
		By the argument for \eqref{eq:savings-identity}, restricting the cliques to order at most $r$ gives $\cp_r(G)=e(G)-s_r(G)$. Together with \eqref{eq:fractional-savings}, the packing estimate gives
		\[
		0\le\cp_r(G)-q_r(G)
		=\phi_r(G)-s_r(G)\le\eta_r(n)n^2.
		\]
		Allowing larger cliques can only decrease the minimum, so $\cp(G)\le\cp_r(G)$.
	\end{proof}
	
	We use Theorem~\ref{thm:transfer} only with $r$ fixed. The finite constructions in Section~\ref{sec:construction} give explicit partitions and do not require this theorem. The error terms in our asymptotic upper bounds are uniform over graphs of the given order.
	
	We shall use two observations repeatedly. If $H$ is an induced subgraph of $G$, then $\cp(H)\le\cp(G)$ and $q(H)\le q(G)$. Simply restrict each clique to $V(H)$ and discard those with fewer than two vertices, adding the weights of coincident cliques in the fractional case. Also, for any two partition numbers $x$ and $y$, we have
	\begin{equation}\label{eq:sum-imbalance}
		xy=\frac{(x+y)^2-(x-y)^2}{4}.
	\end{equation}
	Thus an upper bound on the sum gives an upper bound on the product. For a lower bound on the product we will control the difference as well. Neither argument requires the graph to be self-complementary.
	
	\subsection{Convergence of the maximum product}
	
	We first show that replacing $\cp$ by $q$ has a negligible effect on the normalized product. Theorem~\ref{thm:transfer} bounds the error for cliques of bounded order. To remove the bound on their order, we compare $q_r$ with $q$ directly.
	
	Fix $r\ge3$ and take an optimal fractional partition for $q(G)$. For each clique of order $s>r$, replace each unit of its weight by weight $1/\binom{s-2}{r-2}$ on each of its $r$-cliques. Every edge of the original clique lies in exactly $\binom{s-2}{r-2}$ of these cliques. The replacement therefore preserves the total weight through each edge and costs $\binom s2/\binom r2$ per unit of weight replaced. Since $\sum_K\binom{|V(K)|}{2}z_K=e(G)$, we get
	\begin{equation}\label{eq:cutoff}
		0\le q_r(G)-q(G)\le\frac{e(G)}{\binom r2}.
	\end{equation}
	For each fixed $r$ we may now apply Theorem~\ref{thm:transfer} to get
	\[
	0\le \cp(G)-q(G)\le\frac{e(G)}{\binom r2}+\eta_r(n)n^2.
	\]
	Dividing by $n^2$, taking the upper limit as $n\to\infty$ and then letting $r\to\infty$, we obtain
	\begin{equation}\label{eq:unrestricted-transfer}
		\max_{|V(G)|=n}\big(\cp(G)-q(G)\big)=o(n^2).
	\end{equation}
	
	We now compare the fractional maxima on $n$ and $n-1$ vertices. Deleting a single vertex changes each normalized partition number by only $O(1/n)$. The covariance that arises in the product is therefore of order at most $1/n^2$.
	
	\begin{proposition}\label{prop:convergence}
		The sequences $P(n)/n^4$ and $S(n)/n^2$ converge.
	\end{proposition}
	\begin{proof}
		For $n\ge2$ put $b_n=\binom n2$ and let $A_n=\max_{|V(G)|=n}q(G)q(\overline G)/b_n^2$. For $n\ge3$ choose a graph $G$ attaining this maximum. Delete a uniformly random vertex $v$ and set
		\[
		X=\frac{q(G-v)}{b_{n-1}},\qquad
		Y=\frac{q(\overline G-v)}{b_{n-1}} .
		\]
		Each edge survives exactly $n-2$ of the $n$ possible deletions. Adding optimal fractional partitions of the graphs $G-v$ and dividing all weights by $n-2$ therefore gives a fractional partition of $G$. It follows that
		\[
		q(G)\le\frac{\sum_v q(G-v)}{n-2}
		=\frac{n b_{n-1}}{n-2}\,\mathbb E X=b_n\mathbb E X.
		\]
		The same argument gives $q(\overline G)\le b_n\mathbb E Y$. To estimate the covariance, consider two possible deletions. The resulting graphs have a common induced subgraph on $n-2$ vertices. Restricting a partition to this subgraph cannot increase its cost, and restoring a vertex costs at most $n-2$ single edges. Thus the range of each of $X$ and $Y$ has length at most $(n-2)/b_{n-1}=2/(n-1)$. Measuring squared deviations from the midpoint of each range bounds each variance by $1/(n-1)^2$. By Cauchy--Schwarz,
		\[
		A_{n-1}\ge\mathbb E(XY)\ge
		\mathbb E X\,\mathbb E Y-\frac{1}{(n-1)^2}
		\ge A_n-\frac{1}{(n-1)^2}.
		\]
		Adding $\sum_{j=n}^{\infty}j^{-2}$ to both sides of $A_n\le A_{n-1}+1/(n-1)^2$ shows that $A_n+\sum_{j=n}^{\infty}j^{-2}$ is nonincreasing and bounded below. Thus $A_n$ converges. Each partition number is $O(n^2)$. By \eqref{eq:unrestricted-transfer}, replacing the two fractional partition numbers by their integral counterparts changes their product by $o(n^4)$ uniformly in $G$. It follows that $P(n)/n^4=(b_n/n^2)^2 A_n+o(1)$ converges.
		
		For the sum we can add the two expectation bounds directly. Choosing $G$ to maximize $q(G)+q(\overline G)$ shows that $\max_{|V(G)|=n}(q(G)+q(\overline G))/b_n$ is nonincreasing. Applying \eqref{eq:unrestricted-transfer} once more gives the convergence of $S(n)/n^2$, as proved in~\cite[Theorem~18]{R4}.
	\end{proof}
	
	Vertex deletion bounds each limit from above in terms of a finite fractional maximum. To bound it from below, we start with a graph attaining that maximum and replace each vertex by a large clique. For the next result put
	\[
	p_n=\max_{|V(G)|=n}\frac{q(G)q(\overline G)}{n^4},\qquad
	s_n=\max_{|V(G)|=n}\frac{q(G)+q(\overline G)}{n^2}.
	\]
	\begin{corollary}\label{cor:finite-limits}
		For $n\ge2$,
		\begin{align*}
			p_n-\frac{3}{8n}\ &\le\ \pi
			\ \le\ \left(\frac n{n-1}\right)^2p_n+\frac{1}{4(n-1)},\\
			s_n-\frac{3}{2n}\ &\le\ \sigma
			\ \le\ \frac n{n-1}s_n .
		\end{align*}
	\end{corollary}
	
	\begin{proof}
		The sequences used in the convergence proof are $A_n=4(n/(n-1))^2p_n$ and $2ns_n/(n-1)$. Their limits are $4\pi$ and $2\sigma$, respectively. By the monotonicity proved above,
		\[
		4\pi\le A_n+\sum_{j=n}^{\infty}j^{-2}
		\le A_n+\frac1{n-1},\qquad 2\sigma\le\frac{2n}{n-1}s_n .
		\]
		This gives both upper bounds.
		
		For the lower bounds, color the edges of $G$ red and those of $\overline G$ blue. Replace each vertex by a red clique of order $k$, keeping the original color on all edges between any two classes. Take optimal dual edge weights for $q(G)$ and $q(\overline G)$. Give each edge between two classes the weight of the corresponding original edge and each edge within a class weight $-3$. A blue clique meets each class in at most one vertex, so its weight is at most one.
		
		Now fix a red clique. Let $a_i$ be the number of its vertices in class $i$ and put $a=\max_i a_i$. The original vertices with $a_i>0$ are pairwise adjacent in $G$. Choose each of them independently with probability $a_i/a$. The chosen set has total edge weight at most one, with weight zero if it has fewer than two vertices. Taking expectations gives $\sum_{i<j:\,a_i a_j>0} w_{ij}a_i a_j/a^2\le1$. Thus the edges between classes contribute at most $a^2$ to the weight of the red clique. One class contains $a$ of its vertices, so the total weight is at most
		\[
		a^2-3\binom a2=1-\tfrac12(a-1)(a-2)\le1 .
		\]
		The two partition numbers are therefore at least $k^2q(G)-3n\binom k2$ and $k^2q(\overline G)$, respectively. Their product is at least the product of these bounds, since the second bound is nonnegative and a negative first bound makes the claim trivial. Normalizing by the appropriate powers of $kn$ and letting $k\to\infty$ with $n$ fixed, we obtain
		\[
		\pi\ge \frac{q(G)q(\overline G)}{n^4}
		-\frac{3q(\overline G)}{2n^3},\qquad
		\sigma\ge \frac{q(G)+q(\overline G)}{n^2}-\frac{3}{2n}.
		\]
		Choose $G$ attaining $p_n$ for the first inequality and $s_n$ for the second. For the first, also use $q(\overline G)\le\cp(\overline G)\le n^2/4$.
	\end{proof}
	
	\section{The pentagon construction and exact partitions}
	\label{sec:construction}
	
	We now study clique partitions of the second arrangement from the introduction. The pentagon is triangle-free, so a clique can meet at most two parts. This makes it possible to give a lower bound by checking a short list of clique types. We then use the cases of equality to build minimum partitions.
	
	\subsection{A pentagon with two nonadjacent complete parts}
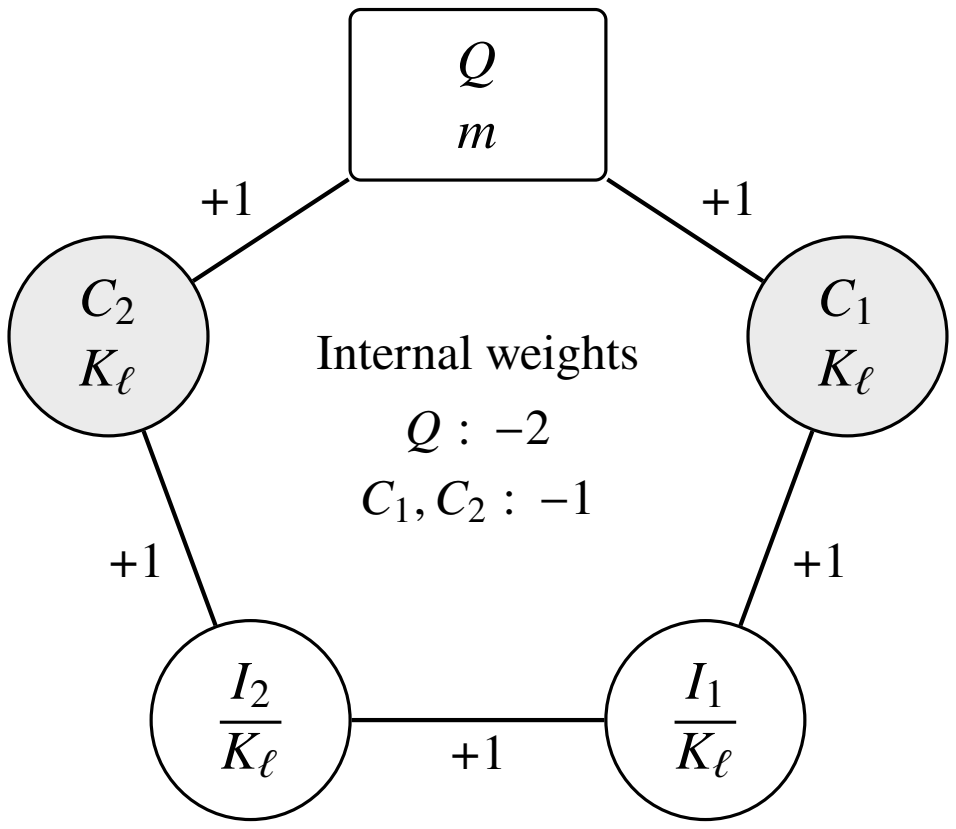
\begin{figure}[ht]
		\centering
		\begin{tikzpicture}[
			scale=0.94,
			transform shape,
			font=\normalsize,
			block/.style={
				draw,
				line width=0.6pt,
				align=center,
				inner sep=2pt,
				outer sep=0.3pt
			},
			complete/.style={
				block,
				circle,
				minimum size=14mm,
				fill=black!8
			},
			independent/.style={
				block,
				circle,
				minimum size=14mm
			},
			core/.style={
				block,
				rounded corners=2pt,
				minimum width=18mm,
				minimum height=12mm
			},
			connection/.style={
				line width=0.8pt
			},
			edgeweight/.style={
				midway,
				auto=left,
				font=\small,
				inner sep=2pt,
				outer sep=1pt
			}
			]
			
			\node[core] (q) at (0,2.30)
			{$Q$\\[1pt]$m$};
			
			\node[complete] (c1) at (2.60,0.60)
			{$C_1$\\[1pt]$K_\ell$};
			
			\node[independent] (i1) at (1.60,-2.10)
			{$I_1$\\[1pt]$\overline{K_\ell}$};
			
			\node[independent] (i2) at (-1.60,-2.10)
			{$I_2$\\[1pt]$\overline{K_\ell}$};
			
			\node[complete] (c2) at (-2.60,0.60)
			{$C_2$\\[1pt]$K_\ell$};
			
			\draw[connection] (q)
			-- node[edgeweight] {$+1$} (c1);
			
			\draw[connection] (c1)
			-- node[edgeweight] {$+1$} (i1);
			
			\draw[connection] (i1)
			-- node[edgeweight] {$+1$} (i2);
			
			\draw[connection] (i2)
			-- node[edgeweight] {$+1$} (c2);
			
			\draw[connection] (c2)
			-- node[edgeweight] {$+1$} (q);
			
			\node[
			font=\small,
			align=center,
			inner sep=0pt
			] at (0,-0.05) {
				Internal weights\\[3pt]
				$Q:\,-2$\\[2pt]
				$C_1,C_2:\,-1$
			};
			
		\end{tikzpicture}
		\caption{The graph $T_\ell(Q)$. Each line represents a complete join.
			The indicated weights give the signed lower bound for every core $Q$.}
		\label{fig:pentagon}
	\end{figure}

	For a graph $Q$ of order $m$ and an integer $\ell\ge0$, construct $T_\ell(Q)$ from five parts in the cyclic order
	\[
	Q,\ C_1,\ I_1,\ I_2,\ C_2.
	\]
	The core induces $Q$. Each $C_i$ induces $K_\ell$ and each $I_i$ is an independent set of order $\ell$. Join every vertex of each part to every vertex of the next part in the cycle, and add no other edges between parts. Thus $T_\ell(Q)$ has order $n=m+4\ell$ and
	\begin{equation}\label{eq:template-size}
		e(T_\ell(Q))=e(Q)+2m\ell+4\ell^2-\ell.
	\end{equation}
	Figure~\ref{fig:pentagon} shows the construction. In the complement the parts occur in the cyclic order $Q,I_1,C_2,C_1,I_2$, with the core now inducing $\overline Q$ and the complete and independent parts interchanged. Hence
	\begin{equation}\label{eq:template-complement}
		\overline{T_\ell(Q)}\cong T_\ell(\overline Q).
	\end{equation}
	This also explains the connection with the construction in~\cite[Section~1.26]{Farrugia1999}. Label the parts consecutively by $0,1,2,3,4$, starting with the core. The permutation $i\mapsto 2i\bmod 5$ interchanges edges and nonedges of the pentagon, fixes the core position and interchanges the clique positions with the independent set positions. When $Q$ is self-complementary, this permutation extends to an isomorphism from $T_\ell(Q)$ to its complement.
	
	\begin{proposition}[Signed lower bound]\label{prop:signed-bound}
		For every graph $Q$ and every integer $\ell\ge0$,
		\begin{equation}\label{eq:W-definition}
			q(T_\ell(Q))\ge W(Q):=2m\ell+2\ell^2+\ell-2e(Q).
		\end{equation}
		In particular, the same lower bound holds for $\cp(T_\ell(Q))$.
	\end{proposition}
	
	\begin{proof}
		Give weight $1$ to every edge between parts, $-1$ to every edge inside $C_1$ or $C_2$, and $-2$ to every edge of $Q$. A clique lies in one part or meets two consecutive parts. In the first case its weight is nonpositive. If it meets both $I_1$ and $I_2$, it consists of a single edge. A clique with one vertex in $I_i$ and $k$ vertices in $C_i$ has weight
		\[
		k-\binom{k}{2}
		=1-\frac{(k-1)(k-2)}2\le1.
		\]
		It remains to consider a clique with $h$ vertices in $Q$ and $k$ vertices in one of the complete parts. Its weight is
		\begin{equation}\label{eq:signed-identity}
			hk-\binom{k}{2}-2\binom{h}{2}
			=1-\frac{(k-h)(k-h-1)+(h-1)(h-2)}2\le1.
		\end{equation}
		Both products on the right are nonnegative for integers $h,k$. The weights are therefore feasible in the fractional dual. Their sum is
		\[
		2m\ell+3\ell^2-2\binom\ell2-2e(Q)=W(Q),
		\]
		which proves the bound.
	\end{proof}
	
	\begin{remark}\label{rem:cut}
		We can also deduce the signed lower bound, with a correction for dense cores, from the cut inequalities of Erd\H{o}s, Faudree and Ordman~\cite[Lemmas~3 and 4]{EFO}. For a cut of a graph $G$ with $s$ crossing edges and $a,b$ edges inside the two sides, their argument gives $q(G)\ge s-a-b-\min(a,b)$. To see why this holds for fractional partitions, give the crossing edges weight $1$ and the edges inside the two sides weights $-1,-2$ in either order. Both choices are feasible by \eqref{eq:signed-identity}. Taking the larger of the two sums gives the stated inequality.
		
		In $T_\ell(Q)$ each of the $\ell^2$ edges between $I_1$ and $I_2$ belongs to no triangle and must therefore appear on its own. Delete these edges and take the cut separating $C_1\cup C_2$ from the remaining vertices. We have $s=2m\ell+2\ell^2$, $a=\ell(\ell-1)$ and $b=e(Q)$. Restoring the deleted edges gives
		\[
		q(T_\ell(Q))\ge W(Q)+\big(e(Q)-\ell(\ell-1)\big)_+ .
		\]
	\end{remark}
	
	\subsection{Choosing the part sizes for every order}
	\label{sec:rounded}
	
	Consider the total weight of the two colors together. Each pair of vertices in different parts contributes $1$, each pair in a peripheral part contributes $-1$, and each pair in the core contributes $-2$. Starting from $\binom n2$, we must therefore subtract two for each pair within a peripheral part and three for each pair within the core. This gives the following choice of part sizes.
	
	\begin{lemma}\label{lem:rounded}
		For the integers $m,h,r$ defined in the introduction, we have
		\begin{align*}
			L(n)&=\max_{x+b_1+b_2+b_3+b_4=n}
			\left\{\binom n2-3\binom x2-2\sum_{i=1}^4\binom{b_i}{2}\right\}\\
			&=\frac{2n(n+2)}7+\frac1{28}
			-\frac{(7m-n-1)^2}{28}-\frac{r(4-r)}4
			\ge \frac{2n(n+2)}7-\frac97 ,
		\end{align*}
		where the maximum is over nonnegative integers. It is attained at $x=m$ with $r$ of the $b_i$ equal to $h+1$ and the rest equal to $h$.
	\end{lemma}
	
	\begin{proof}
		Consider the cost of adding vertices to the five parts, where the cost is the amount subtracted from $\binom n2$. The successive costs in the first part are $0,3,6,\ldots$, and those in each of the other four parts are $0,2,4,\ldots$. To minimize the total cost we take the $n$ smallest entries of these five lists, counting multiplicities. This selects an initial segment of each list.
		
		We check that the proposed sizes give such a selection. Since $7m-4\le n\le7m+2$, we have
		\[
		h\ge\lfloor 3m/2\rfloor-1,\qquad
		\left\lceil\frac{n-m}{4}\right\rceil\le\lfloor 3m/2\rfloor+1.
		\]
		Hence $3(m-1)\le2h$ and $2(\lceil(n-m)/4\rceil-1)\le3m$. No selected entry exceeds any unselected one, proving optimality.
		
		We can also quantify the loss for arbitrary part sizes. Put $\mu=(n-x)/4$. Whenever $x+\sum_{i=1}^4 b_i=n$, completing the square gives
		\begin{equation}\label{eq:size-loss}
			\begin{aligned}
				&\binom n2-3\binom x2-2\sum_{i=1}^4\binom{b_i}{2}\\
				&\qquad=\frac{2n(n+2)}7+\frac1{28}
				-\frac{(7x-n-1)^2}{28}-\sum_{i=1}^4(b_i-\mu)^2 .
			\end{aligned}
		\end{equation}
		At the proposed sizes the last sum equals $r(4-r)/4$. The final inequality follows from $|7m-n-1|\le3$ and $r(4-r)\le4$.
	\end{proof}
	
	\begin{proof}[Proof of Theorem~\ref{thm:lower-main}]
		Let $n\ge5$. Use the pentagon of Figure~\ref{fig:pentagon} with an $m$-vertex core $Q$, allowing the four peripheral parts to have different sizes. Let $c_i=|C_i|$ and $b_i=|I_i|$. Give the first $r$ parts in the list $C_1,I_1,C_2,I_2$ size $h+1$ and the others size $h$. Color the graph red and its complement blue. The clique inequalities in Proposition~\ref{prop:signed-bound} hold for arbitrary part sizes, so the signed weights are feasible in both colors.
		
		Put $M=\binom m2$. Counting edges in each color gives the respective weight totals
		\begin{align*}
			W_R&=m(c_1+c_2)+c_1b_1+b_1b_2+c_2b_2
			-\binom{c_1}2-\binom{c_2}2-2e(Q),\\
			W_B&=m(b_1+b_2)+b_1c_2+c_1c_2+c_1b_2
			-\binom{b_1}2-\binom{b_2}2-2(M-e(Q)).
		\end{align*}
		Thus $W_R+W_B=L(n)$ and
		\[
		W_R-W_B=\lambda_r+2M-4e(Q),\qquad
		(\lambda_0,\lambda_1,\lambda_2,\lambda_3)
		=(0,m-2h,1,m-2h-1).
		\]
		Since $m\ge1$ and $4h+r=n-m\le6m+2$, we have $2h\le3m$ when $r=1$ and $2h\le3m-1$ when $r=3$. Hence $|\lambda_r|\le2m\le2M+2$, where the second inequality is equivalent to $(m-1)(m-2)\ge0$. In particular, $(\lambda_r+2M)/4$ lies in $[-1/2,M+1/2]$. Choose $e(Q)$ to be a nearest integer to this number among the integers in $[0,M]$. Every such edge count is realizable. The rounding error is at most $1/2$, so $|W_R-W_B|\le2$.
		
		By Lemma~\ref{lem:rounded}, $L(n)>2$, so both totals are positive. Taking $a=W_R$ and $b=W_B$ proves the first assertion. In particular, $S(n)\ge L(n)$, and \eqref{eq:sum-imbalance} gives
		\[
		P(n)\ge W_RW_B\ge \frac{L(n)^2}{4}-1
		\ge \left(\frac{n(n+2)}7-\frac9{14}\right)^2-1 .
		\]
		If $L(n)$ is odd, then $W_R-W_B$ is also odd. Thus the two totals differ by exactly one and $P(n)\ge\lfloor L(n)^2/4\rfloor$.
	\end{proof}
	
	\subsection{Exact integer partitions}
	
	To attain the signed lower bound, it suffices to partition the edges into cliques of weight one. We first use copies of $K_4$ to cover the core edges. The following lemma gives a sufficient condition for completing the partition.
	\begin{lemma}[Exact completion]\label{lem:exact-completion}
		Suppose that to each edge of $Q$ we can assign a pair of vertices in $C_1$ or in $C_2$ so that no pair occurs twice and the pairs assigned to edges incident with any one core vertex are disjoint. Then
		\[
		\cp(T_\ell(Q))=W(Q).
		\]
	\end{lemma}
	
	\begin{proof}
		If $\ell=0$, the hypotheses force $Q$ to be edgeless, and then both sides are zero. So assume $\ell\ge1$. For each core edge take the copy of $K_4$ on its endpoints and the assigned pair. These cliques are edge disjoint. Indeed, the assigned pairs are distinct, and disjointness at each core vertex ensures that no edge from the core to a peripheral part occurs twice.
		
		Label the vertices of each $C_i$ and each $I_i$ by $\mathbb Z/\ell\mathbb Z$. For every uncovered edge $\{a,b\}$ of $C_i$, form a triangle with the vertex of $I_i$ labeled $a+b$. Edges with the same sum form a matching, so these triangles are edge disjoint. They also share no edge with the chosen copies of $K_4$. All remaining edges run between parts. Take each as a $K_2$.
		
		Every clique in the resulting partition has weight one under the weighting of Proposition~\ref{prop:signed-bound}. The partition therefore has exactly $W(Q)$ members, attaining the signed lower bound.
	\end{proof}
	
	\begin{proof}[Proof of Theorem~\ref{thm:exact-main}]
		It suffices to construct an assignment for the complete graph on $X_0,\dots,X_{t-1},\allowbreak Y_0,\dots,Y_{t-1}$, since we may then restrict it to any subgraph. In each $C_i$ choose disjoint sets $A,B$ of sizes $t,2t$, respectively. Read the subscripts on $A$ modulo $t$ and those on $B$ modulo $2t$, using separate copies of the labels in the two parts. We use the following assignment.
		\begin{center}
			\renewcommand{\arraystretch}{1.15}
			\begin{tabular}{@{}lll@{}}
				\toprule
				Core edge & Part & Assigned pair\\\midrule
				$X_iY_j$ for all $i,j$ & $C_1$ & $\{A_{i+j},B_{i+2j}\}$\\
				$X_iX_j$ for $i<j$ & $C_2$ & $\{A_{i+j},B_{i+2j}\}$\\
				$Y_iY_j$ for $i<j$ & $C_2$ & $\{A_{i+j},B_{i+2j+t}\}$\\\bottomrule
			\end{tabular}
		\end{center}
		Subtracting the first subscript from the second modulo $t$ recovers $j$, and the first subscript then determines $i$. In $C_2$ the shift by $t$ distinguishes edges on the $X$ vertices from those on the $Y$ vertices. Thus no pair occurs twice.
		
		At a fixed core vertex the $A$-labels are distinct within each part. For the $B$-labels, fixing either index makes the label an injective function of the other. In particular, $2j\equiv2j'\pmod{2t}$ forces $j=j'$ for $0\le j,j'<t$. In $C_2$ we must also compare $(k,i)$ and $(i,j)$ for $k<i<j$. The second subscripts differ by $2j-i-k$, strictly between $0$ and $2t$. This proves disjointness at each core vertex.
		
		Restrict the assignment to $Q$ and apply Lemma~\ref{lem:exact-completion}. The same argument for $\overline Q$, together with \eqref{eq:template-complement}, gives the complementary formula. For $K_{t,t}$ the two core edge counts are $t^2$ and $t^2-t$, giving the stated values.
		
		For the self-complementary example, let $u\ge1$ and form $Q_u$ from four parts $W_0,W_1,W_2,W_3$ of order $u$. Make $W_1,W_2$ complete and $W_0,W_3$ independent. Add the complete joins $W_0W_2,W_0W_3,W_1W_3$ and no other edges between parts. The permutation $(0\ 1\ 3\ 2)$ of the parts, preserving labels within each part, reverses adjacency. Thus $Q_u$ is self-complementary, with
		\[
		|V(Q_u)|=4u,\qquad e(Q_u)=4u^2-u.
		\]
		By \eqref{eq:template-complement}, $T_{6u}(Q_u)$ is also self-complementary. It has $n=28u$ vertices. Taking $t=2u$ in the formula just proved gives
		\[
		\cp(T_{6u}(Q_u))=2(4u)(6u)+2(6u)^2+6u-2(4u^2-u)
		=112u^2+8u=\frac{n(n+2)}7.
		\]
	\end{proof}
	
	For $n=14t$ we can balance the two partition numbers by choosing the core edge count. Take $\ell=3t$ and any $2t$-vertex core with $\lfloor\binom{2t}2/2\rfloor$ edges. Since $\binom{2t}2=t(2t-1)$, Theorem~\ref{thm:exact-main} gives two partition numbers with mean $28t^2+4t$ and difference $2(t\bmod 2)$. Their product is
	\[
	(28t^2+4t)^2-(t\bmod 2).
	\]
	This exceeds the product for the bipartite core by $t^2-(t\bmod 2)$ when $t>1$. The two products agree when $t=1$.
	
	\subsection{Exact partitions for unequal peripheral orders}
	
	For the rounded orders of Theorem~\ref{thm:lower-main}, a complete part can be one vertex larger than the adjacent independent part. The triangle construction in Lemma~\ref{lem:exact-completion} may then leave one matching uncovered. We show how to cover this matching using a single core vertex.
	
	\begin{proposition}\label{prop:attain}
		Let $m\ge1$ and let $b_0$ be a positive integer coprime to six such that $m\le 2b_0^2$. Suppose the four peripheral parts have orders at least $2b_0^2$ and differ in order by at most one. Then for every pentagon $G$ with these parts and any core of order $m$,
		\[
		\cp(G)=W_R,\qquad \cp(\overline G)=W_B,
		\]
		where the totals are as in the proof of Theorem~\ref{thm:lower-main}. In particular, these equalities hold for the rounded orders whenever $n$ is sufficiently large.
	\end{proposition}
	
	\begin{proof}
		Put $A=(\mathbb Z/b_0\mathbb Z)^2$ and $s=|A|=b_0^2$. We first arrange the unordered pairs of elements of $A$ in an array whose rows and columns are indexed by $A$. We require that no element occur twice in a row or column and that the transpose of every occupied cell be empty. We construct a skew Room square with its diagonal pairs omitted (see~\cite{Stinson} for the terminology). For $b_0=1$ a single empty cell suffices. Assume for the construction of the array that $b_0>1$.
		
		Define $R(x,y)=(-y,x-y)$. Then $R^2+R+I=0$, so $R^3=I$. The maps $I-R$ and $I+R$ are invertible, since their determinants are $3$ and $1$, respectively. Each nonzero orbit of $R$ is disjoint from its negative. Indeed, if $R^ju=-u$, applying $R^j$ three times gives $u=-u$, and $2$ is invertible modulo $b_0$. Let $D$ be the union of one orbit from each pair of opposite orbits. Then $RD=D$ and $D,-D$ partition $A\setminus\{0\}$. For $z\in A$ and $u\in D$, enter
		\[
		\{z+u,z-Ru\}\quad\text{in cell}\quad(z,z+(I-R)u).
		\]
		Since $(I-R)D$ contains exactly one element of each opposite pair, all occupied cells are distinct and their transposes are empty. Relative to the row index the two entries have offsets $u,-Ru$, and relative to the column index they have offsets $Ru,-u$. Since $RD=D$, the two offsets in a fixed row, taken together as $u$ ranges over $D$, exhaust $A\setminus\{0\}$ exactly once. The same is true in each column. Finally, $(I+R)D$ contains one element of each opposite pair. Thus each nonzero difference up to sign occurs for a unique $u\in D$. Translating the pair by $z$ then gives every unordered pair exactly once.
		
		For all $b_0$, label the $m$ core vertices injectively by elements of two disjoint copies of $A$. This is possible since $m\le2s$. In each color choose two disjoint sets of size $s$ in each complete peripheral part. Index one set by the rows and the other by the columns of the array. Each cell now specifies one peripheral pair, consisting of the vertex with its row index and the vertex with its column index.
		
		For an edge joining the two copies, let $i$ and $j$ be the indices of its endpoints in the first and second copies, respectively. Assign this edge to the cell $(i+j,i+2j)$ in the first complete part. The difference of the coordinates recovers $j$, so no cell occurs twice. Incident edges have distinct rows and columns since multiplication by $2$ is bijective on $A$. In the second complete part, assign the edges within the first copy to the cells containing their endpoints, and use the transposed array for the second copy. The original and transposed arrays have disjoint sets of occupied cells, so no peripheral pair is used twice. At a fixed vertex, the assigned cells have distinct rows and distinct columns. These are the two properties needed for the $K_4$ construction in Lemma~\ref{lem:exact-completion}.
		
		In each color retain the assignments for the actual core edges and take the corresponding copies of $K_4$. Fix a complete peripheral part of order $l$ and a core vertex $v$. The pairs in this part assigned to edges incident with $v$ form a matching. Extend it to a matching $J$ of size $\lfloor l/2\rfloor$. Label the part by $\mathbb Z/l\mathbb Z$ so that the pairs of $J$ are precisely those whose labels sum to $1$ modulo $l$. This is possible because the involution $a\mapsto1-a$ has one fixed point for odd $l$ and none for even $l$.
		
		Complete each uncovered edge of $J$ to a triangle through $v$. Both edges to $v$ are available, since every assigned pair at $v$ in this part already belongs to $J$. The remaining $l-1$ sum classes are matchings, and the adjacent independent part has at least $l-1$ vertices. Choose a distinct vertex for each class and complete its uncovered edges to triangles through that vertex. Repeat in the other complete part and take each remaining cross edge as a $K_2$. Every clique in the partition has signed weight one, proving both formulas.
		
		For the rounded orders take the least integer $b_0\ge\sqrt{m/2}$ coprime to six. Every four consecutive integers include one coprime to six, so $2b_0^2=m+O(\sqrt m)$. As $h/m\to3/2$, we have $2b_0^2\le h$ for all sufficiently large $n$.
	\end{proof}
	
	\section{A quadratic bound from triangles and induced paths}
	\label{sec:pure-upper}
	
	We now turn to an arbitrary red and blue coloring of $K_n$. How many cliques can we save by grouping edges in each color? One way to find large monochromatic cliques is to use Ramsey bounds. Rohatgi, Urschel and Wellens~\cite[Section~3.2.2]{R4} combine such bounds with estimates for fractional packings. For the case of two copies of $K_5$ as Ramsey targets, see~\cite{angeltveit2026r55}. Related problems in which one edge may be missing from one or both targets are studied in~\cite{angeltveit2026almost,goedgebeur2022bounds,lidicky2021semidefinite}.
	
	Our argument counts triangles and walks of length two. For a related estimate for $q_4$, see~\cite[Section~6]{StabilityPaper}. Here we can use the inequality for every monochromatic $K_5$. To do so, we must also account for the copies of $K_4$ that lie in few or no larger cliques.
	
	There is a useful distinction between the two ways in which an extension can fail. Suppose that a vertex is adjacent to both ends of an edge of a copy of $K_4$ in one color. It may miss one or both of the other vertices in that color. In the first case we obtain three walks of length two and in the second we obtain four. Counting all of these walks, while controlling how often a walk is used, gives the improvement in our bounds.
	
	\subsection{The inequality in one color}
	
	Put
	\[
	R=\frac{11}{10},\qquad \eta=\frac1{55},\qquad
	\delta=\frac1{120},\qquad \tau=\frac13 .
	\]
	For a clique $U$ in a graph $F$, write $N_F(U)$ for the set of vertices adjacent to every vertex of $U$, and $c_U=|N_F(U)|$. We use $e,T,L,Q$ for cliques of orders $2,3,4,5$, respectively. Each sum over cliques counts unordered vertex sets. In particular, the notation $T\subset L$ always refers to a triangle in a copy of $K_4$. Put
	\[
	C_T=\max_{e\subset T}c_e,\qquad
	C_L=\max_{e\subset L}c_e,\qquad M_L=\max_{T\subset L}c_T .
	\]
	For any triangle $T$ in $L$, we have $1\le c_T\le M_L\le C_T$. Indeed, the fourth vertex belongs to $N_F(T)$, and each triangle in $L$ shares an edge with $T$.
	
	For edge weights $y$ on $F$, let
	\[
	J(F,y)=\sum_{\{e,f\}\in\mathcal P(F)}(y_e-y_f)^2,
	\]
	where $\mathcal P(F)$ consists of the unordered pairs of edges forming an induced path of length two in $F$. Each such path has a unique middle vertex.
	
	\begin{theorem}\label{thm:open-wedge}
		Let $F$ be a graph with nonnegative edge weights such that every $j$-clique has weight at least $\binom j2-1$ for $j=3,4,5$. Cap the weights at $8/3$ and call the resulting weights $y_e$. Let $d_v=d_F(v)$ and $m_v=\sum_{u\in N_F(v)}y_{uv}$. If $t(F)$ counts the triangles of $F$, then
		\begin{equation}\label{eq:additional-surplus}
			\sum_v\left(2d_vm_v-\frac R2 m_v^2\right)
			\ge (8-\eta)t(F)+\delta\sum_{L\subseteq F}\frac1{M_L}+\frac R2 J(F,y).
		\end{equation}
	\end{theorem}
	
	For a dual solution $w$ for $q_5(F)$ we will apply the theorem to the weights $1-w_e$. The coefficient $R/2=11/20$ in the quadratic term will be important when we combine the colors. In the proof, all edge weights and clique sums refer to the capped weights $y_e$ unless we say otherwise. Any triangle whose weight decreased contains an edge of weight $8/3$. Thus every triangle still has weight at least two. For $K_4$ and $K_5$ we must allow for a possible decrease below the original lower bound.
	
	For a triangle $T$ with capped weights $a,b,c$, write
	\[
	H(T)=4(a+b+c-2)+\eta-R(ab+bc+ca).
	\]
	For a larger clique $U$, let $H(U)=\sum_{T\subset U}H(T)$. Put $D(a)=2a-Ra^2/2$. Let $\mathcal W$ consist of the ordered walks $(v,x,z)$ of length two for which $vz\notin E(F)$, including walks with $v=z$. We first note that
	\begin{equation}\label{eq:walk-expansion}
		\begin{aligned}
			\sum_v\left(2d_vm_v-\frac R2m_v^2\right)%&
            -(8-\eta)t(F)%\\
			%&
            =\sum_T H(T)+\sum_{(v,x,z)\in\mathcal W}D(y_{vx})+\frac R2 J(F,y).
		\end{aligned}
	\end{equation}
	Indeed, each edge of weight $a$ incident with $x$ gives a diagonal term $D(a)$ at $x$. Two distinct edges of weights $a,b$ incident with $x$ contribute
	\[
	2(a+b)-Rab=D(a)+D(b)+\frac R2(a-b)^2.
	\]
	If their other ends are adjacent, the contributions at the three vertices of the triangle sum to $H(T)+8-\eta$. Otherwise $D(a)$ and $D(b)$ account for the two orientations of an induced path, and the square contributes to $RJ(F,y)/2$ exactly once. The diagonal term counts the walk returning to its starting vertex once. This proves \eqref{eq:walk-expansion}.
	
	\subsection{Three local estimates}
	
	We will divide the term for each walk between triangles and copies of $K_4$. For $u\ge0$ put
	\[
	d=\frac2{11},\qquad K=\frac43,\qquad
	g(u)=\min\left\{K,\frac R2(u-d)_+^2\right\}.
	\]
	For $0\le a,b\le8/3$ define
	\[
	B(a,b)=\frac{a}{a+b}g(a+b),\qquad
	A(a,b)=D(a)-B(a,b),
	\]
	with $B(0,0)=0$. Thus $B(a,b)+B(b,a)=g(a+b)$. Both functions are nonnegative. Indeed, for $u>0$, $g(u)/u\le\min\{K/u,Ru/2\}\le\sqrt{KR/2}<1$. Thus $B(a,b)\le a\le D(a)$ if $a\le1$. If $1\le a\le8/3$, concavity gives $D(a)\ge\min\{D(1),D(8/3)\}\ge K\ge B(a,b)$.
	
	\begin{lemma}\label{lem:local-triangle}
		For every triangle $T$ with weights $a,b,c$,
		\[
		H(T)+A(a,b)+A(b,a)\ge0 .
		\]
	\end{lemma}
	\begin{proof}
		Put $u=a+b$. We have
		\[
		H(T)+D(a)+D(b)=6u-8-\frac R2u^2+(4-Ru)c+\eta.
		\]
		For $u\le2$ the coefficient of $c$ is positive. Substituting $c\ge2-u$ gives the lower bound $R(u-d)^2/2\ge g(u)$. This identity explains our choice of $d$ and $\eta$. On $[2,16/3]\times[0,8/3]$ the expression is concave in each variable separately. Its four corner values, even without $\eta$, are $9/5,33/5,376/45,152/45$, all larger than $K$. Subtracting $g(u)$ proves the claim.
	\end{proof}
	
	\begin{lemma}\label{lem:local-four}
		Suppose $h=\delta-H(L)>0$. Let $S$ be the sum of the six weights of $L$. For any pair of opposite edges let $\ell_0$ be the sum of their weights minus $S/3$. Then $5\le S<6$ and, with $e_0=S-5$,
		\begin{equation}\label{eq:four-shortfall}
			h\le\frac{97}{88}-\frac{18}{5}e_0-\frac{3R}{4}\ell_0^2 .
		\end{equation}
	\end{lemma}
	\begin{proof}
		Let $s_1,s_2,s_3$ be the sums on the three pairs of opposite edges, with $s_1=S/3+\ell_0$. Write $J_L$ for the sum of the products of weights over unordered pairs of adjacent edges. Then
		\[
		H(L)=8S-32+4\eta-RJ_L,\qquad
		J_L=\sum_{i<j}s_is_j\le\frac{S^2}3-\frac34\ell_0^2.
		\]
		Indeed, two edges are adjacent precisely when they belong to different opposite pairs, and $s_2s_3\le(S-s_1)^2/4$. Suppose $S<5$. Some edge was capped at $8/3$. Deleting one of its ends leaves a triangle, so $S\ge14/3$. The two triangles avoiding the capped edge have combined weight at least four. They count the opposite edge twice and the four remaining edges once each. Thus the opposite edge has weight at least $4+8/3-S$, and the four remaining edges have total weight $w\le2S-28/3\le2/3$. Grouping the opposite pairs as above gives
		\[
		J_L\le(S-w)w+w^2/4\le5w-3w^2/4\le3,
		\]
		since the last quadratic is increasing on $[0,2/3]$. Together with $S\ge14/3$, this gives $H(L)>\delta$.
		
		Now put $f_4(S)=8S-32-RS^2/3$. On $[6,16]$ this concave quadratic has endpoint values $14/5$ and $32/15$, so again $H(L)>\delta$. This leaves $5\le S<6$. Since $f_4(5)=-7/6$ and $f_4'(S)\ge18/5$ on this interval, we have
		\[
		H(L)\ge -7/6+(18/5)e_0+4\eta+(3R/4)\ell_0^2.
		\]
		This gives \eqref{eq:four-shortfall} since $\delta+7/6-4\eta=97/88$.
	\end{proof}
	
	\begin{lemma}\label{lem:local-five}
		Every copy $Q$ of $K_5$ satisfies $2H(Q)\ge5(\delta+\tau)$.
	\end{lemma}
	\begin{proof}
		Let $S$ be the total weight of $Q$, let $p_i$ be the weight incident with vertex $i$ inside $Q$, and let $J$ count products on adjacent edges as in Lemma~\ref{lem:local-four}. Then
		\[
		H(Q)=12S-80+10\eta-RJ,\qquad
		J=\frac12\sum_i p_i^2-\sum_e y_e^2.
		\]
		We have $S\ge26/3$. Indeed, if an edge $xy$ was capped, add the six triangle inequalities obtained by taking one of $x,y$ and two of the other three vertices. Each edge except $xy$ occurs twice, so $S-8/3\ge6$. Without capping we have $S\ge9$.
		
		Suppose first that a four-vertex face has weight $s<5$. The proof of Lemma~\ref{lem:local-four} gives $s\ge14/3$ and bounds the contribution from pairs in this face by three. Deleting any vertex of the face leaves a triangle of weight at least two, so each vertex has incident weight at most $s-2\le3$ within the face. The four edges to the fifth vertex therefore contribute at most $3(S-s)$ in products with edges of the face. Their six pairwise products sum to at most $3(S-s)^2/8$ by Cauchy--Schwarz. Thus
		\[
		J\le3+3(S-14/3)+\tfrac38(S-14/3)^2.
		\]
		Here $26/3\le S\le5+4(8/3)=47/3$. Substitution gives a concave lower bound for $12S-80-RJ$ with endpoint values $9/10$ and $1479/80$.
		
		We may now suppose that every four-vertex face has weight at least five. Then $p_i\le\min\{S-5,32/3\}$. Writing $P=\sum_i p_i^2$, we also have $J\le(P+S^2)/6$, since
		\[
		0\le\sum_{i<j}\left(y_{ij}-\frac{p_i+p_j}{3}
		+\frac S6\right)^2
		=\sum_e y_e^2-\frac P3+\frac{S^2}6 .
		\]
		The table lists the bounds on $J$ and the endpoint values of the resulting concave lower bounds for $12S-80-RJ$. At the open endpoint in the first row we give the limit from below.
		\[
		\begin{array}{@{}clc@{}}
			\toprule
			S & \text{Upper bound on }J & \text{Endpoint values}\\
			\midrule
			{}[26/3,9) & S(S-5)-64/9-(S-8/3)^2/9 & 19/15,\ 911/810\\
			{}[9,10]   & (9S^2-120S+500)/6 & 41/60,\ 10/3\\
			{}[10,47/3]  & S^2/2-5S/3 & 10/3,\ 311/180\\
			{}[47/3,80/3]& S^2/6+32S/9 & 311/180,\ 16/3\\
			\bottomrule
		\end{array}
		\]
		If $S<9$, at least one edge was capped at $8/3$. The first row follows by applying Cauchy--Schwarz to the other nine weights and using $P\le2S(S-5)$. For $9\le S\le10$ we maximize $P$ subject only to $0\le p_i\le S-5$ and $\sum_i p_i=2S$. If two entries lie strictly between their bounds, we can shift weight from the smaller to the larger until one reaches a bound. This cannot decrease $P$. Since $0\le20-2S\le S-5$, the resulting five entries are four copies of $S-5$ and one of $20-2S$. Thus $P\le4(S-5)^2+(20-2S)^2$. In the last two rows we use $P\le2S\min\{S-5,32/3\}$. In all cases $H(Q)\ge41/60+10\eta=571/660>41/48=5(\delta+\tau)/2$.
	\end{proof}
	
	\subsection{Averaging over larger cliques and counting walks}
	
	\begin{proof}[Proof of Theorem~\ref{thm:open-wedge}]
		We average the triangle terms in \eqref{eq:walk-expansion} over larger cliques. For a five-vertex clique $Q$ put
		\[
		P_Q=\max_{L\subset Q}M_Lc_L .
		\]
		For each $L\subset Q$ we have $M_Lc_L\le P_Q\le M_LC_L$. For the upper bound, $c_L\le C_L$ handles the face $L$ itself. For any other face $L'$ of $Q$, we have $N_F(L')\subseteq N_F(L\cap L')$, so $c_{L'}\le M_L$. Every triangle of $L'$ contains an edge of $L$, giving $M_{L'}\le C_L$. It follows that
		\begin{align*}
			0\le\alpha_T&:=1-\sum_{L\supset T}\frac1{M_L}
			\le1-\frac{c_T}{C_T},\\
			0\le\beta_L&:=\frac1{M_L}-\sum_{Q\supset L}\frac1{P_Q}
			\le\frac1{M_L}\left(1-\frac{c_L}{C_L}\right).
		\end{align*}
		The two sums have $c_T$ and $c_L$ terms, respectively. If either count is zero the corresponding sum is empty. Otherwise the bounds follow from $c_T\le M_L\le C_T$ and the bounds on $P_Q$ above.
		
		Each triangle of $Q$ lies in exactly two of its four-vertex faces. Thus $\sum_{L\subset Q}(H(L)-\delta)=2H(Q)-5\delta$. Expanding $\alpha_T$ and $\beta_L$ and applying Lemma~\ref{lem:local-five} gives
		\begin{align}
			\sum_T H(T)-\delta\sum_L\frac1{M_L}
			&=\sum_T\alpha_T H(T)+\sum_L\beta_L(H(L)-\delta)
			+\sum_Q\frac{2H(Q)-5\delta}{P_Q}\notag\\
			&\ge\sum_T\alpha_T H(T)+
			\sum_L\left[\beta_L(H(L)-\delta)
			+\tau\left(\frac1{M_L}-\beta_L\right)\right].
			\label{eq:shifted-averaging}
		\end{align}
		The last step uses $\sum_L(1/M_L-\beta_L)=5\sum_Q 1/P_Q$. We now assign nonnegative amounts to walks in $\mathcal W$. We must show that no walk receives more than its term in \eqref{eq:walk-expansion} and that the amounts assigned cover all negative contributions in \eqref{eq:shifted-averaging}.
		
		\smallskip\noindent \emph{The assignments.} In each triangle $T=xyv$ choose a single edge $xy$ attaining $C_T$. Exactly $C_T-c_T$ common neighbors $z$ of $x,y$ are nonadjacent to $v$, including $z=v$. For each of them assign
		\[
		\frac{A(y_{vx},y_{vy})}{C_T}\ \text{to }(v,x,z),
		\qquad
		\frac{A(y_{vy},y_{vx})}{C_T}\ \text{to }(v,y,z).
		\]
		The total is $(1-c_T/C_T)(A(y_{vx},y_{vy})+A(y_{vy},y_{vx}))$. By Lemma~\ref{lem:local-triangle} and $A\ge0$, this is at least $\alpha_T(-H(T))_+$.
		
		In each $L$ with $H(L)<\delta$, fix an edge $xy$ attaining $C_L$. Let $z$ range over the $C_L-c_L$ common neighbors of $x,y$ that fail to extend $L$. For every $v\in L$ nonadjacent to $z$ and every $j\in L$ adjacent to $z$, assign to the walk $(v,j,z)$ the amount
		\begin{equation}\label{eq:walk-charge}
			\frac1{C_L}\sum_{k\in L\setminus\{v,j\}}
			\frac{1}{c_{vjk}}
			\begin{cases}
				B(y_{vj},y_{vk}) & \text{if }zk\in E(F),\\
				D(y_{vj})        & \text{if }zk\notin E(F).
			\end{cases}
		\end{equation}
		We use $c_{vjk}$ for the common neighbor count of the triangle $vjk$. It is positive since the triangle lies in $L$.
		
		\smallskip\noindent \emph{The total assigned to one walk.} Fix a walk $(v,j,z)$ receiving a contribution. Each term assigned to it comes from a triangle $vjk$ or from a copy of $K_4$ containing $v,j,k$, for some $k\in U:=N_F(\{v,j\})$. In particular $|U|=c_{vj}>0$. We group these terms by $k$, counting the two summands in \eqref{eq:walk-charge} separately.
		
		Fix $k\in U$. The triangle $T=vjk$ can contribute only if its chosen edge is $jk$ and $zk$ is an edge. Its denominator is $C_T\ge |U|$. Exactly $c_{vjk}$ copies of $K_4$ contain $T$. Each contributes at most once for this $k$, since we chose just one edge in each copy. Its denominator is $C_Lc_{vjk}\ge |U|c_{vjk}$. If $c_{vjk}=0$ there is no such term.
		
		If $zk$ is an edge, the contributions for this $k$ sum to at most
		\[
		\frac{A(y_{vj},y_{vk})+B(y_{vj},y_{vk})}{|U|}
		=\frac{D(y_{vj})}{|U|}.
		\]
		If $zk$ is a nonedge, the triangle contributes nothing. We may therefore use the full $D$ in \eqref{eq:walk-charge} and get the same upper bound. When $z=v$, every $k\in U$ falls in the first case. Although several cliques may contribute to $(v,j,v)$, this walk occurs just once in \eqref{eq:walk-expansion}. In all cases, summing over $k\in U$ gives at most $D(y_{vj})$.
		
		\smallskip\noindent \emph{The total assigned by one copy of $K_4$.} Fix $L=xyvw$ with $h=\delta-H(L)>0$, where $xy$ is its chosen edge. Set $M=M_L$, $C=C_L$, $N=C-c_L$ and $\mu=c_L/N$. Here $N\ge2$ since $v,w$ themselves are among the $N$ choices of $z$. For each such $z$ let $W_z$ be $MC$ times the sum of the amounts assigned by $L$ for this $z$. Each summand in \eqref{eq:walk-charge} now has a factor $M/c_{vjk}\ge1$. We will prove
		\begin{equation}\label{eq:local-average}
			\frac1N\sum_z W_z+\tau\mu\ge h .
		\end{equation}
		Indeed, $0\le\beta_L\le N/(MC)$ and $1/M-\beta_L\ge c_L/(MC)$. Multiplying \eqref{eq:local-average} by $N/(MC)$ therefore shows that the assigned amounts, together with $\tau(1/M-\beta_L)$, cover $\beta_L h$ in \eqref{eq:shifted-averaging}.
		
		Write $a=y_{vx}, b=y_{vy}, a'=y_{wx}, b'=y_{wy}, c=y_{vw}$ and put $u=a+b$, $u'=a'+b'$, $U_0=u+u'$. We use Lemma~\ref{lem:local-four} for the opposite edges $xy,vw$, so $\ell_0=2S/3-U_0$. With $h_0=97/88$ and $\lambda=1-11e_0/4$, \eqref{eq:four-shortfall} gives
		\begin{equation}\label{eq:h-control}
			0<h\le h_0\lambda,\qquad
			2(h_0-h)\ge\frac{3R}{2}(10/3-U_0)_+^2 .
		\end{equation}
		Here $11h_0/4=97/32<18/5$ and $S\ge5$. In particular $0<\lambda\le1$. Also $U_0>2$, since otherwise the second inequality would give $2(h_0-h)\ge(3R/2)(4/3)^2>2h_0$.
		
		Say that $z$ misses a vertex if they are nonadjacent, including when they coincide. If $z$ misses both $v$ and $w$, there are four walks. In \eqref{eq:walk-charge} the terms indexed by the triangles $xyv,xyw$ give at least $g(u)+g(u')$ after pairing $B(a,b)$ with $B(b,a)$ and likewise for $a',b'$. The other four terms use $D$ in full. Since $D(t)\ge8t/15$ for $0\le t\le8/3$, we get
		\begin{align*}
			W_z&\ge g(u)+g(u')+D(a)+D(b)+D(a')+D(b')\\
			&\ge \min\{K,R(U_0/2-d)_+^2\}+\frac8{15}U_0 .
		\end{align*}
		If neither $g$ term reaches $K$, the last line follows by convexity of $t\mapsto(t-d)_+^2$. The lower bound is increasing in $U_0$. At $5/2$ it equals $4/3+2209/1760>2h_0+\tau=335/132$. For $2<U_0<5/2$ it exceeds its value $119/66>9/5$ at $2$, while \eqref{eq:h-control} gives $2h+\tau\le335/132-(3R/2)(5/6)^2<9/5$. Thus $W_z\ge2h+\tau$ in both ranges.
		
		If $z$ misses only $v$, the three walks go through $x,y,w$. Each pair $j,k$ of these middle vertices gives two $B$ terms in opposite orders, with the same factor $M/c_{vjk}\ge1$. Pairing them gives
		\[
		W_z\ge L_v:=g(a+b)+g(a+c)+g(b+c).
		\]
		Define $L_w$ by replacing $a,b$ with $a',b'$. We need the bounds
		\begin{equation}\label{eq:two-spokes}
			L_v,L_w\ge A_0\lambda,\qquad L_v+L_w\ge2h+\tau,
			\qquad A_0=\frac{64}{165}.
		\end{equation}
		Adding the three triangle inequalities at $v$ gives $S+a+b+c\ge6$. Thus, using convexity when no term reaches $K$,
		\[
		L_v\ge\min\{K,(2R/3)(1-e_0-3d/2)_+^2\}\ge A_0\lambda .
		\]
		Indeed, $1-3d/2=8/11$, and the tangent at $e_0=0$ to the second function in the minimum is $A_0(1-11e_0/4)$. This is at most $K$. The same proof applies to $L_w$.
		
		For the second bound, if both $L_v$ and $L_w$ are at least $K$, their sum is at least $2K>2h_0+\tau$. Otherwise, by symmetry we may assume $L_v<K$. Thus no term in $L_v$ reaches $K$. If none reaches $K$ in $L_w$ either, then
		\[
		L_v\ge R\left(\tfrac12(u-d)_+^2+(u/2-d)_+^2\right)
		\ge \tfrac{3R}4(u-4d/3)_+^2 .
		\]
		For the first inequality we used $c\ge0$ and averaged $a$ and $b$. For the second, write $(u/2-d)_+^2=(u-2d)_+^2/4$ and apply convexity with weights $2/3$ and $1/3$. Adding the bound for $L_w$ and using \eqref{eq:h-control} and Cauchy--Schwarz gives
		\begin{align*}
			L_v+L_w+2(h_0-h)
			&\ge\frac{3R}8(U_0-8d/3)_+^2+
			\frac{3R}2(10/3-U_0)_+^2\\
			&\ge\frac{3R}{10}(10/3-8d/3)^2
			=\frac{2209}{825}>2h_0+\tau.
		\end{align*}
		Now suppose a term of $L_w$ reaches $K$. If two do, then $L_w\ge2K>2h_0+\tau$. Otherwise the arguments of the two remaining terms sum to at least $u'$. Hence
		\[
		L_w\ge K+R(u'/2-d)_+^2,\qquad
		L_v\ge\frac{2R}3(u-3d/2)_+^2 .
		\]
		The three quantities $u-3d/2$, $u'-2d$ and $10/3-U_0$ sum to $10/3-7d/2$. Replacing them by their positive parts can only increase the sum. Applying Cauchy--Schwarz with coefficients $2/3$, $1/4$ and $3/2$ in these bounds and \eqref{eq:h-control} gives
		\[
		L_v+L_w+2(h_0-h)
		\ge K+\frac{R(10/3-7d/2)^2}{3/2+4+2/3}
		=\frac{16061}{6105}>2h_0+\tau .
		\]
		This proves \eqref{eq:two-spokes}.
		
		\smallskip\noindent \emph{Averaging over the choices of $z$.} If both $L_v,L_w$ are at least $h$, then every $W_z$ is at least $h$. Otherwise suppose $L_v<h$. Put $W=\min\{L_w,2h+\tau\}$. By \eqref{eq:two-spokes} we have $L_v+W\ge2h+\tau$, so $W>h>L_v$. Whenever $z$ misses $w$, we have $W_z\ge W$.
		
		Let $p=(c_{xyw}-c_L)/N$ be the proportion of choices missing only $v$. We have $p<1$ since $z=w$ misses $w$. When $p$ is large, the factors $M/c_T$ in \eqref{eq:walk-charge} improve our estimate for the three walks at $v$. Indeed, each face $T$ of $L$ containing $v$ shares an edge $e$ with $xyw$. We have $N_F(T)\cup N_F(xyw)\subseteq N_F(e)$ and $N_F(T)\cap N_F(xyw)=N_F(L)$. Consequently
		\[
		c_T\le C-c_{xyw}+c_L=N(1-p+\mu),\qquad
		M\ge c_{xyw}=N(p+\mu).
		\]
		For $z$ missing only $v$, every factor $M/c_T$ in the three walks at $v$ is therefore at least both $1$ and $(p+\mu)/(1-p+\mu)$. Thus
		\[
		\frac1N\sum_z W_z+\tau\mu
		\ge (1-p)W+p L_v\max\left\{1,\frac{p+\mu}{1-p+\mu}\right\}
		+\tau\mu .
		\]
		For $p\le1/2$ this is at least $(W+L_v)/2\ge h$ since $W>L_v$. For $p>1/2$ put $q=1-p+\mu>0$. The ratio is $1+(2p-1)/q$. By the arithmetic--geometric mean inequality,
		\[
		\frac{p L_v(2p-1)}q+\tau q
		\ge 2\sqrt{\tau L_v p(2p-1)}
		\ge 2(2p-1)\sqrt{\tau L_v},
		\]
		where the last step uses $p\ge2p-1\ge0$. Since $\mu=q-(1-p)$, we obtain the convex combination
		\[
		\frac1N\sum_z W_z+\tau\mu
		\ge 2(1-p)\,\frac{L_v+W-\tau}{2}
		+(2p-1)\bigl(L_v+2\sqrt{\tau L_v}\bigr).
		\]
		The first quantity being averaged is at least $h$. For the second, \eqref{eq:two-spokes} and $\sqrt\lambda\ge\lambda$ give
		\[
		L_v+2\sqrt{\tau L_v}
		\ge \lambda\bigl(A_0+2\sqrt{\tau A_0}\bigr)>\lambda h_0\ge h,
		\]
		since $4\tau A_0-(h_0-A_0)^2=1319/193600>0$. This proves \eqref{eq:local-average}.
		
		The sum of all assigned amounts is at most $\sum_{(v,j,z)\in\mathcal W}D(y_{vj})$. Adding it to the last line of \eqref{eq:shifted-averaging} makes the contribution of each triangle and each copy of $K_4$ nonnegative. The term $RJ(F,y)/2$ in \eqref{eq:walk-expansion} has not been used. Keeping this term gives \eqref{eq:additional-surplus}.
	\end{proof}
	
	\subsection{Combining the two colors}
	\label{sec:four-refinement}
	
	We first give a finite inequality. We then retain the quadratic term in Theorem~\ref{thm:open-wedge} to improve its leading constant. Throughout, $F_R=G$ and $F_B=\overline G$. For each color $i$ take optimal dual weights $w_e$ for $q_5(F_i)$ and apply Theorem~\ref{thm:open-wedge} to $1-w_e$. The deficits $1-w_e$ are nonnegative by the edge constraints and have the required sums on cliques by \eqref{eq:fractional-dual}. Write $d_v^i,m_v^i$ for the degrees and capped weighted degrees. Put
	\[
	h_v^i=d_v^i-m_v^i/2,\qquad
	X_i=\frac1{n^2}\sum_v h_v^i .
	\]
	Summing over the vertices gives $n^2X_i=2e(F_i)-\sum_{e\in E(F_i)}y_e$. Since $0\le y_e\le1-w_e$, it follows that
	\begin{equation}\label{eq:capped-total}
		0\le e(F_i)+q_5(F_i)
		=2e(F_i)-\sum_{e\in E(F_i)}(1-w_e)
		\le n^2X_i\le 2e(F_i).
	\end{equation}
	Let $T_0=t(G)+t(\overline G)$ and $r_v=d_v^R-d_v^B$. Every triangle using both colors contributes twice to $\sum_v d_v^R d_v^B$. As $d_v^R+d_v^B=n-1$, this gives
	\begin{equation}\label{eq:two-color-count}
		8T_0=\frac{n(n-1)(n-5)}3+\sum_v r_v^2,\qquad
		\sum_{i,v}(d_v^i)^2=4T_0+\frac{n(n^2-1)}3.
	\end{equation}
	
	\begin{theorem}\label{thm:pure-upper}
		For every graph $G$ on $n\ge1$ vertices,
		\begin{equation}\label{eq:fractional-ellipse}
			\bigl(e(G)+q_5(G)\bigr)^2+
			\bigl(e(\overline G)+q_5(\overline G)\bigr)^2
			\le \frac{n^2(n^2-1)}3 .
		\end{equation}
		In particular,
		\[
		q_5(G)+q_5(\overline G)\le n\sqrt{\frac{2(n^2-1)}3}-\binom n2 .
		\]
	\end{theorem}
	\begin{proof}
		Put $B_0=\sum_{i,v}(m_v^i)^2$. We first show $B_0\ge4T_0/11$. This is immediate if $T_0=0$. Otherwise, each triangle has capped weight at least two, and each edge $xy$ lies in at most $(d_x^i+d_y^i)/2$ triangles of its color. Summing the triangle weights gives
		\[
		4T_0\le\sum_i\sum_{xy\in E(F_i)}(d_x^i+d_y^i)y_{xy}
		=\sum_{i,v}d_v^i m_v^i.
		\]
		For $n\ge7$, apply Cauchy--Schwarz and use $T_0\ge n(n-1)(n-5)/24$ from \eqref{eq:two-color-count} to get
		\[
		\frac{B_0}{T_0}\ge\frac{16T_0}{4T_0+n(n^2-1)/3}
		\ge\frac{4(n-5)}{3(n-1)}\ge\frac4{11}.
		\]
		For $3\le n\le6$ each triangle has sum of squared weights at least $4/3$, and each edge occurs in at most $n-2$ triangles. Thus $B_0\ge2\sum_e y_e^2\ge8T_0/(3(n-2))\ge4T_0/11$.
		
		Since $(R-1)B_0/2\ge\eta T_0$, Theorem~\ref{thm:open-wedge} summed over the two colors gives
		\[
		2\sum_{i,v}\bigl((d_v^i)^2-(h_v^i)^2\bigr)
		=\sum_{i,v}\left(2d_v^i m_v^i-\tfrac12(m_v^i)^2\right)\ge8T_0.
		\]
		By \eqref{eq:two-color-count}, $\sum_{i,v}(h_v^i)^2\le n(n^2-1)/3$. Apply Cauchy--Schwarz in each color and use \eqref{eq:capped-total} to obtain \eqref{eq:fractional-ellipse}. A second application of Cauchy--Schwarz gives the bound on the sum.
	\end{proof}
	
	To improve the asymptotic bound, we will use the whole coefficient $R/2$ in \eqref{eq:additional-surplus}. The sum of the reciprocals $1/M_L$ gives a further gain from monochromatic copies of $K_4$. Write $k_4(F)$ for the number of four-element vertex sets spanning a clique in $F$. For completeness we give a short moment argument following Giraud~\cite{Giraud}. See also Wolf~\cite[Section~3.4]{Wolf}.
	
	\begin{lemma}\label{lem:multiplicity}
		For every graph $G$ on $n\ge1$ vertices,
		\[
		\frac{24}{n^4}\bigl(k_4(G)+k_4(\overline G)\bigr)
		\ge \kappa-\frac6n,
		\]
		where $\kappa$ is given by \eqref{eq:intro-gamma}.
	\end{lemma}
	
	\begin{proof}
		Represent the two edge colors by signs $z_{ij}=z_{ji}\in\{-1,1\}$ and set $z_{ii}=1$. We draw vertices independently and uniformly with replacement. Different indices denote independent draws, which may give the same vertex. Let $\kappa_G$ be the probability that all six signs on four draws agree. Define
		\[
		d_i=\mathbb E_j z_{ij},\quad s=\mathbb E_i d_i^2,\quad
		t=\mathbb E_i d_i,\quad C_{ij}=\mathbb E_k z_{ik}z_{jk},
		\quad r=\mathbb E_{i,j} C_{ij}^2.
		\]
		Let $Z$ be the expected product of all six signs and put $Y_{ij}=z_{ij}(d_i+d_j)/2$. The indicator that all signs agree is $2^{-6}\big(\prod(1+z_{ij})+\prod(1-z_{ij})\big)$, where both products run over the six pairs of positions in the sample. Expanding and taking expectations gives
		\[
		32\kappa_G=1+12s+3t^2+3r+12\mathbb E_{i,j}(C_{ij}Y_{ij})+Z.
		\]
		Only terms corresponding to an even number of edges survive. Among the two-edge subsets there are twelve pairs of adjacent edges and three pairs of disjoint edges. The four-edge subsets consist of three cycles and twelve triangles with a pendant edge. Conditioning on opposite vertices $i,j$ of a cycle gives a contribution of $\mathbb E C_{ij}^2$. For a triangle $ijk$ with pendant edge $il$, the conditional expectation given $i,j$ is $C_{ij}z_{ij}d_i$. By symmetry its expectation is $\mathbb E(C_{ij}Y_{ij})$.
		
		For independent draws $i,j$ write $C=C_{ij}$ and $Y=Y_{ij}$. Conditioning on $k$ gives $\mathbb E C=\mathbb E_k d_k^2=s$. Similarly $\mathbb E Y=s$, and $z_{ij}^2=1$ gives $\mathbb E Y^2=(s+t^2)/2$. Applying $12ab\ge-9a^2/4-16b^2$ to $a=C-s$, $b=Y-s$ gives
		\[
		12\mathbb E(CY)\ge 12s^2-\tfrac94(r-s^2)
		-16\bigl((s+t^2)/2-s^2\bigr).
		\]
		Since $t^2\le s$, substitution yields
		\[
		32\kappa_G\ge 1+\tfrac34 r-s+\tfrac{121}4s^2+Z.
		\]
		To bound $Z$, condition on the first three sampled vertices and apply Cauchy--Schwarz. This gives
		\[
		Z^2\le\mathbb E_{i,j,k}
		\left(\mathbb E_l z_{il}z_{jl}z_{kl}\right)^2
		=\mathbb E_{l,l'} C_{ll'}^3\le r-(r-s)^2.
		\]
		The equality follows by expanding the square using independent draws $l,l'$. For the last inequality, $C=C_{ll'}$ satisfies $C\le1$, so Cauchy--Schwarz gives
		\[
		(s-r)^2=(\mathbb E[C(1-C)])^2
		\le (1-s)\mathbb E[C^2(1-C)]\le r-\mathbb E C^3 .
		\]
		Finally, $(6/5)(Z+5/12)^2\ge0$ gives $Z\ge-5/24-(6/5)Z^2$. Substituting the bound for $Z^2$, putting $x=r-s$ and completing the squares gives
		\begin{align*}
			32\kappa_G&\ge 1-\frac5{24}+\frac65 x^2-\frac9{20}x
			+\frac{121}4s^2-\frac{29}{20}s\\
			&\ge 1-\frac5{24}-\frac{27}{640}-\frac{841}{48400}
			=\frac{850411}{1161600}=32\kappa.
		\end{align*}
		Each monochromatic four-set accounts for exactly $24$ ordered samples with distinct entries. The probability of a repeated vertex is at most $6/n$, by summing over the six pairs of positions. Thus
		\[
		\kappa\le \kappa_G\le
		\frac{24}{n^4}\bigl(k_4(G)+k_4(\overline G)\bigr)+\frac6n .
		\]
		This also covers $n<4$.
	\end{proof}
	
	\subsection{The difference between the two colors}
	
	We record the two-color inequality in a form that also applies to dual weights for $q$. For any pair of feasible dual solutions for $q_5(F_R)$ and $q_5(F_B)$ use the same capped deficits $y_e=\min\{1-w_e,8/3\}$ and the same notation $d_v^i,m_v^i,r_v$ as above. Put
	\[
	c_0=1-\eta/8=439/440,\qquad
	m_v=m_v^R+m_v^B,\qquad p_v=m_v^R-m_v^B,\qquad
	J=\frac1{n^3}\sum_{i\in\{R,B\}}J(F_i,y).
	\]
	Since $2\sum_i d_v^im_v^i=(n-1)m_v+r_vp_v$ and $2\sum_i(m_v^i)^2=m_v^2+p_v^2$, summing \eqref{eq:additional-surplus} over the colors and using \eqref{eq:two-color-count} gives
	\begin{align}
		\sum_v\left((n-1)m_v-\frac R4 m_v^2\right)
		&\ge c_0\frac{n(n-1)(n-5)}3+\delta\sum_L\frac1{M_L}
		+\frac R2 n^3J\notag\\
		&\quad+\sum_v\left(c_0r_v^2-r_vp_v+\frac R4p_v^2\right).
		\label{eq:combined}
	\end{align}
	Here $L$ runs through the copies of $K_4$ of both colors. We first use \eqref{eq:combined} without the term involving $J$.
	
	\begin{proposition}\label{prop:variance}
		Take optimal dual weights for $q_5$ in both colors. With $X_i$ as in Section~\ref{sec:four-refinement}, set
		\[
		X=X_R+X_B,\qquad Y=X_R-X_B,\qquad
		Z=\frac{1}{2n^2}\sum_v p_v,\qquad U=\gamma+1/2 .
		\]
		Then
		\begin{equation}\label{eq:variance-pair}
			X^2+Y^2+\tfrac{21}{220}Z^2\le U^2+\frac8{39n}.
		\end{equation}
		In particular,
		\[
		\frac{q_5(G)+q_5(\overline G)}{n^2}\le\gamma+\frac1{2n}+\frac4{39Un}.
		\]
	\end{proposition}
	\begin{proof}
		We separate the two differences in \eqref{eq:combined} by the identity
		\[
		c_0r^2-rp+\frac R4p^2
		=\frac{219}{220}(r-p/2)^2+\frac{21}{880}p^2
		+\frac{(r-p)^2}{440}.
		\]
		
		By definition,
		\[
		\frac1{n^2}\sum_v m_v=2(1-1/n-X),\qquad
		\frac1{n^2}\sum_v(r_v-p_v/2)=Y.
		\]
		Put $\rho=1-1/n$. Drop the last nonnegative square in the identity above and apply Cauchy--Schwarz to the sums of $m_v^2$, $(r_v-p_v/2)^2$ and $p_v^2$. The first sum occurs with a negative coefficient on the left of \eqref{eq:combined}, so this gives an upper bound on that side. Also, $M_L\le n$ and Lemma~\ref{lem:multiplicity} give $\sum_L 1/M_L\ge(\kappa-6/n)n^3/24$. Dividing by $n^3$ yields
		\[
		2\rho(\rho-X)-R(\rho-X)^2
		\ge \frac{c_0}3\rho(1-5/n)+\frac{\delta}{24}(\kappa-6/n)
		+\frac{219}{220}Y^2+\frac{21}{220}Z^2 .
		\]
		In particular, for $f(X)=2(1-X)-R(1-X)^2$ we have
		\begin{equation}\label{eq:scalar}
			f(X)\ge\frac{c_0}3+\frac{\delta\kappa}{24}
			+\frac{219}{220}Y^2+\frac{21}{220}Z^2-\frac1{5n}.
		\end{equation}
		Indeed, expanding $\rho$ gives the sharper error term
		\[
		-\frac{1-X}{5n}+\frac{2(1-c_0)-\delta/4}{n}
		+\frac{5c_0/3-(2-R)}{n^2}\ge-\frac1{5n},
		\]
		since $X\ge0$ by \eqref{eq:capped-total} and the last two terms are positive.
		
		By \eqref{eq:intro-gamma}, $4/5<U<9/10$ and $f(U)=c_0/3+\delta\kappa/24$. Put $\theta=R-(R-1)/U$. Completing the square gives
		\[
		f(X)-f(U)=\theta(U^2-X^2)-\frac{R-1}{U}(X-U)^2
		\le\theta(U^2-X^2).
		\]
		Since $39/40<\theta<89/90<219/220$, subtracting $f(U)$ in \eqref{eq:scalar} and dividing by $\theta$ proves \eqref{eq:variance-pair}.
		
		By \eqref{eq:capped-total}, $X^2+Y^2=2(X_R^2+X_B^2)$ bounds $2\sum_i(e(F_i)+q_5(F_i))^2/n^4$ from above. In particular, \eqref{eq:variance-pair} gives $X\le\sqrt{U^2+8/(39n)}\le U+4/(39Un)$. Thus
		\[
		\frac{q_5(G)+q_5(\overline G)}{n^2}
		\le X-\frac{\binom n2}{n^2}\le\gamma+\frac1{2n}+\frac4{39Un}.
		\]
	\end{proof}
	
	Theorem~\ref{thm:transfer} with $r=5$ therefore gives $S(n)/n^2\le\gamma+O(n^{-1})+2\eta_5(n)$. Section~\ref{sec:unrestricted} will improve the upper bound $\sigma\le\gamma$ by using the induced paths in \eqref{eq:combined}.
	
	\subsection{The weighted sum and the product}
	
	When we extend a partition of the core in a pentagon, a weighted sum of the two partition numbers appears in the linear term of the product bound~\cite[Section~6]{StabilityPaper}. We can estimate this sum directly for $\cp$ and $q_5$. The same calculation gives a bound on the product that improves on $\gamma^2/4$ whenever the two edge densities differ by a positive constant.
	
	\begin{corollary}\label{cor:density}
		For a graph $G$ on $n$ vertices put
		\[
		x=\frac{e(G)}{n^2},\qquad y=\frac{e(\overline G)}{n^2},\qquad
		a=\frac{\cp(G)}{n^2},\qquad b=\frac{\cp(\overline G)}{n^2}.
		\]
		Write $d=a-b$ and $\Delta=x-y$. Uniformly as $n\to\infty$,
		\begin{align}
			4(ax+by)&\le\gamma-\tfrac59(d-\Delta)^2
			-\tfrac19(d+\Delta)^2+o(1),\label{eq:weighted}\\
			ab&\le\frac{\gamma^2}4-\frac{2\Delta^2}{25}+o(1).
			\label{eq:density-loss}
		\end{align}
		Both estimates also hold with $q_5$ in place of $\cp$.
	\end{corollary}
	\begin{proof}
		Put $s=a+b$, $a'=X_R-x$ and $b'=X_B-y$, with $X_R,X_B$ as in Proposition~\ref{prop:variance}. By \eqref{eq:capped-total}, $q_5(G)/n^2\le a'\le x$ and $q_5(\overline G)/n^2\le b'\le y$. Thus Theorem~\ref{thm:transfer} gives $a\le a'+\eta_5(n)$ and $b\le b'+\eta_5(n)$. For $q_5$ we may omit $\eta_5(n)$.
		
		Both pairs lie in $[0,x]\times[0,y]$. To pass from one to the other in \eqref{eq:variance-pair}, we must compare the whole quadratic expression, since an individual squared difference can increase when a coordinate decreases. Put
		\[
		F(a,b)=2(x+a)^2+2(y+b)^2+\tfrac{21}{220}(d-\Delta)^2.
		\]
		Since $-x\le d-\Delta=(y-b)-(x-a)\le y$, we have
		\[
		\frac{\partial F}{\partial a}=4(x+a)+\tfrac{21}{110}(d-\Delta)\ge0,
		\qquad
		\frac{\partial F}{\partial b}=4(y+b)-\tfrac{21}{110}(d-\Delta)\ge0.
		\]
		Starting from $(a,b)$, decrease each coordinate to the smaller of its two values. Each decrease is at most $\eta_5(n)$, and the derivatives are uniformly bounded. Increasing the coordinates from there to $(a',b')$ cannot decrease $F$. Thus $F(a,b)\le F(a',b')+O(\eta_5(n))$. Since $Y=a'-b'+\Delta$ and $Y+Z=\sum_v r_v/n^2=2\Delta$, we have
		\[
		F(a',b')=X^2+Y^2+\tfrac{21}{220}Z^2 .
		\]
		Using \eqref{eq:variance-pair} and $x+y=1/2-1/(2n)$, we conclude that
		\begin{equation}\label{eq:joint}
			(s+1/2)^2+(d+\Delta)^2+\tfrac{21}{220}(d-\Delta)^2
			\le(\gamma+1/2)^2+o(1).
		\end{equation}
		Put $E=(d+\Delta)^2+(21/220)(d-\Delta)^2$. Subtracting $(s+1/2)^2$ in \eqref{eq:joint} gives
		\[
		E\le(\gamma-s)(1+\gamma+s)+o(1)
		=(\gamma-s)(1+2\gamma)-(\gamma-s)^2+o(1).
		\]
		Thus $\gamma-s\ge E/(1+2\gamma)-o(1)$. Since $\gamma<7/22$, we have $1/(1+2\gamma)>11/18$ and $(11/18)(21/220)>1/18$. Substitution into $4(ax+by)=s+\tfrac12(d+\Delta)^2-\tfrac12(d-\Delta)^2+O(1/n)$ gives \eqref{eq:weighted}.
		
		For the product we show that $\gamma^2-4ab\ge8\Delta^2/25-o(1)$. Suppose first that $s\ge4/15$. Since $\gamma>5/16$,
		\[
		\frac{\gamma+s}{1+\gamma+s}\ge\frac{139}{379}>\frac{11}{30}.
		\]
		Multiplying the first bound on $E$ by this ratio and completing the square gives
		\begin{align*}
			\gamma^2-4ab
			&=\gamma^2-s^2+d^2\\
			&\ge d^2+\tfrac{11}{30}(d+\Delta)^2+
			\tfrac7{200}(d-\Delta)^2-o(1)\\
			&=\frac{841}{600}\left(d+\frac{199}{841}\Delta\right)^2
			+\frac{1359}{4205}\Delta^2-o(1)\\
			&\ge \frac8{25}\Delta^2-o(1).
		\end{align*}
		For smaller $s$ we use $|\Delta|\le|d|+1/2-s$, which follows from $a\le x$ and $b\le y$. By Cauchy--Schwarz,
		\[
		\tfrac8{25}\Delta^2\le d^2+\tfrac8{17}(1/2-s)^2.
		\]
		On $[1/10,4/15]$ the concave quadratic $(5/16)^2-s^2-\tfrac8{17}(1/2-s)^2$ has endpoint values $269/21760$ and $181/195840$. Both are positive, so $\gamma^2-s^2+d^2\ge8\Delta^2/25$ throughout this interval. Finally, if $s\le1/10$, then $\gamma^2-4ab\ge(5/16)^2-1/100 >2/25\ge8\Delta^2/25$. Dividing by four gives \eqref{eq:density-loss}.
	\end{proof}
	
	\section{Weights on induced paths}\label{sec:unrestricted}
	
	We now complete the proof of Theorem~\ref{thm:limits}. The key term is $J$ in \eqref{eq:combined}. A large value of $\sigma$ would leave little room for differences between the two edge weights on an induced path. On the other hand, an optimal fractional partition then uses many single edges. Each has dual weight one. By considering the other edges at their endpoints we shall obtain a conflicting lower bound.
	
	\subsection{Two estimates for the dual weights}
	
	Consider feasible dual weights for $q(G)$ and $q(\overline G)$. Thus every monochromatic clique has total edge weight at most one. We call the weighting \emph{extremal} if its total is $n^2s_n$, the maximum over all colorings and all such weights. Write $d_e=d_{ij}=1-w_{ij}$ for the deficit on an edge $e=ij$. For this section put $d_{ii}=4$ and $D_i=n^{-1}\sum_jd_{ij}$. All deficits are nonnegative, and their sum on every monochromatic triangle is at least two.
	
	\begin{lemma}\label{lem:rows}
		In an extremal weighting, $d_{ij}\le4$ and $\max_iD_i-\min_iD_i\le4/n$. In particular, $D_i=1-2\sigma+o(1)$ uniformly in $i$.
	\end{lemma}
	\begin{proof}
		For a monochromatic clique containing distinct vertices $i,j$, write $A_i,A_j$ for the sums of the weights from these vertices to the remaining set $S$ and $B$ for the sum within $S$. Choose each vertex of $S$ independently with probability $1/2$ and adjoin $i$. Taking expectations gives $A_i/2+B/4\le1$. Adding the inequality for $j$ gives $A_i+A_j+B\le4$. We could therefore raise any edge weight below $-3$ to $-3$ while preserving feasibility. This contradicts extremality, proving $d_{ij}\le4$.
		
		We may also replace $i$ by a copy of $j$, using the same colors and weights from both copies to the other vertices and joining the copies by an edge of either color and weight $-3$. For a clique containing both copies the preceding estimate applies with $A_i=A_j$. The change in the total weight is $n(D_i-D_j)-3-w_{ij}$. Extremality and $w_{ij}\le1$ give the asserted bound on the range. The average of the row means is $1+3/n-2s_n$, and $s_n\to\sigma$ by Corollary~\ref{cor:finite-limits}.
	\end{proof}
	
	Suppose the edges from a vertex $v$ to a set $S$ are all blue. For any blue pair $ij$ in $S$, the triangle through $v$ gives $d_{ij}\ge2-d_{vi}-d_{vj}$. The following lemma turns these inequalities into a lower bound for the mean deficit within $S$. It applies to any feasible weighting, with the colors interchangeable.
	
	\begin{lemma}\label{lem:field}
		Let $S$ be a nonempty vertex set and let $0\le h_i\le2/3$ for $i\in S$. Suppose every blue pair in $S$ satisfies
		\[
		d_{ij}\ge 2-h_i-h_j .
		\]
		Then, for every probability vector $p$ on $S$,
		\begin{equation}\label{eq:field}
			\sum_{i,j\in S}p_ip_jd_{ij}+\sum_{i\in S}p_i h_i
			\ge\frac{23}{24}.
		\end{equation}
	\end{lemma}
	
	\begin{proof}
		Replace each blue deficit by $2-h_i-h_j$ and each diagonal entry by $2-2h_i$. This can only decrease the left side. Minimize the new expression over all probability vectors and choose a minimizer of smallest support. Each blue entry is the average of the two corresponding diagonal entries. Moving mass between those two vertices with their sum fixed therefore gives an affine function. A blue pair in the support would allow us to drop a vertex. Thus the support is a red clique.
		
		Write $D_2$ for the matrix on this clique with the original deficits off the diagonal and two on the diagonal. The expression to be bounded is now
		\[
		p^{\mathsf T}D_2p+\sum_i p_i(1-2p_i)h_i.
		\]
		Apply Theorem~\ref{thm:dense-signed} in the appendix with $c=1$ to the red clique on the support. Its weight matrix $W$ has diagonal $-1$ and satisfies $p^{\mathsf T}Wp\le1/24$. Since $D_2$ is the all-ones matrix minus $W$, we obtain $p^{\mathsf T}D_2p\ge23/24$. This proves \eqref{eq:field} if every $p_i\le1/2$.
		
		Otherwise let $p_0=x>1/2$ and $A=\sum_{i\ne0}p_i d_{0i}$. For $i,j\ne0$ the triangle inequality gives $(D_2)_{ij}\ge2-d_{0i}-d_{0j}$, also when $i=j$. Hence
		\[
		p^{\mathsf T}D_2p\ge2x^2+2(1-x)^2+2(2x-1)A .
		\]
		The term involving the $h_i$ is at least $-2x(2x-1)/3$. Writing $s=x-1/2$, we find that the full expression is at least $1+8s^2/3-2s/3\ge23/24$.
	\end{proof}
	
	\subsection{The upper bounds for the limits}
	
	\begin{proof}[Proof of Theorem~\ref{thm:limits}]
		Proposition~\ref{prop:convergence} proves convergence. The lower bounds follow from Theorem~\ref{thm:lower-main}. It remains to show that $\sigma<0.31478$, since $\pi\le\sigma^2/4$ and $0.31478^2/4<0.02477162$.
		
		Suppose $\sigma\ge0.31478$. Take extremal weightings as $n\to\infty$. By Lemma~\ref{lem:rows}, uniformly in $v$,
		\[
		D_v=1-2\sigma+o(1)\le\lambda+o(1),
		\qquad \lambda=0.37044 .
		\]
		These weights satisfy the dual constraints for $q_5$ in both colors. Optimality for $q_5$ is not needed in \eqref{eq:combined}. We use that inequality with the capped deficits $y_e=\min\{d_e,8/3\}$. As before, $d_v^i$ denotes the degree in color $i$ and $m_v^i$ the sum of the incident $y_e$ in that color. Recall that $R=11/10$, $\delta=1/120$, $r_v=d_v^R-d_v^B$, $p_v=m_v^R-m_v^B$ and $m_v=m_v^R+m_v^B$. Let $K$ be the number of monochromatic copies of $K_4$ divided by $n^4$, and put
		\[
		C=\frac{439}{1320}+\frac{\kappa}{24}(2\delta-\delta^2),\quad
		U=n^{-3}\sum_v r_v^2,\quad
		z_v=(r_v-p_v/2)/n,\quad V=\frac1n\sum_v z_v^2 .
		\]
		After division by $n^3$ the last sum in \eqref{eq:combined} is at least $U/18+U/100+3V/4$. Indeed, with $r=r_v/n$ and $z=z_v$, the quadratic divided by $n^2$ is
		\[
		\frac{43}{440}r^2-\frac15rz+\frac{11}{10}z^2
		\ge\frac{r^2}{18}+\frac{r^2}{100}+\frac34z^2 .
		\]
		Indeed, subtracting the right side leaves $\tfrac7{20}(z-2r/7)^2+\tfrac{499}{138600}r^2$. Also $m_v/n\le D_v$ and hence $a_n=n^{-2}\sum_v m_v\le\lambda+o(1)$. Since $\sum_v m_v^2\ge n^3a_n^2$ and $x-Rx^2/4$ is increasing on $[0,1]$, we have
		\begin{equation}\label{eq:budget}
			\lambda-R\lambda^2/4
			\ge \frac{439}{1320}+\frac U{18}+\frac U{100}+\frac34V+\frac R2J
			+\frac{\delta}{n^3}\sum_L\frac1{M_L}-o(1).
		\end{equation}
		\smallskip\noindent \emph{The contribution of copies of $K_4$.} Let $t_L$ be the third largest of $|r_v|/n$ for $v\in L$. Each triangle in $L$ has a vertex of degree at most $n(1+t_L)/2$ in its color, so
		\[
		\frac n{M_L}\ge\frac{2}{1+t_L}\ge2-2t_L,\qquad
		\frac1{n^4}\sum_L t_L^2\le\frac U{18}.
		\]
		Indeed $3t_L^2\le\sum_{v\in L}r_v^2/n^2$ and a vertex belongs to at most $\binom{n-1}{3}$ copies of $K_4$. Cauchy--Schwarz and completion of the square give
		\[
		\frac U{18}+\frac{\delta}{n^3}\sum_L\frac1{M_L}
		\ge \frac U{18}+2\delta K-2\delta\sqrt{KU/18}
		\ge (2\delta-\delta^2)K .
		\]
		Since $K\ge\kappa/24-o(1)$ by Lemma~\ref{lem:multiplicity}, \eqref{eq:budget} yields
		\begin{equation}\label{eq:spend}
			\frac U{100}+\frac34 V+\frac R2J
			\le\lambda-R\lambda^2/4-C+o(1)<\frac{112}{10^6}
		\end{equation}
		for all sufficiently large $n$. For the strict comparison, using just $\kappa>0.0228$ in $C$ gives $\lambda-R\lambda^2/4-C<0.0001114$.
		
		\smallskip\noindent \emph{A threshold in one color neighborhood.} We show that the small upper bound in \eqref{eq:spend} is incompatible with the number of edges of weight one. Set
		\[
		c=23/24,\qquad g=1/24<1-\lambda/2-2\lambda/c,\qquad s=g/(2-c)=1/25.
		\]
		Fix a vertex $v$ and a color $i$. Let $b=d_v^i/n$, $H=m_v^i/n$, and let $u$ be the number of incident edges of color $i$ and weight one, divided by $n$. The threshold will depend on both $b$ and $u$. First, for $0\le t\le2/3$ write
		\[
		S=\{j:vj\text{ has color }i,\ d_{vj}\le t\},\qquad
		a=|S|/n,\qquad h=\frac1n\sum_{j\in S}d_{vj}.
		\]
		Let $n^2E(t)$ be the number of induced paths of color $i$ centered at $v$ with exactly one end in $S$.
		
		By Lemma~\ref{lem:field}, with $h_j=d_{vj}$ and uniform masses on $S$, we have
		\[
		ca^2-ah\le\frac1{n^2}\sum_{j,k\in S}d_{jk}
		\le a\max_j D_j\le a(\lambda+o(1)).
		\]
		Thus $ca\le\lambda+h+o(1)$, also when $S$ is empty. Take $j\in S$ and a neighbor $k$ of $v$ in color $i$ outside $S$. If $jk$ has color $i$, then $d_{jk}\ge2-y_{vj}-y_{vk}$ by the triangle through $v$. Capping does not affect this assertion, since if a term was capped the right side is negative. Pairs of the other color form induced paths through $v$. Allowing an error of two for each of these $n^2 E(t)$ pairs and summing the rows in $S$ gives
		\[
		a\lambda+o(1)\ge ca^2-ah+a\big(2(b-a)-(H-h)\big)
		-(b-a)h-2E(t).
		\]
		All error terms are uniform in $v,i,t$. Write $\psi(t)=a-h/c$. On rearranging we get
		\begin{align*}
			2E(t)&\ge a(2b-H-2\lambda/c)
			+(2-c)a(\lambda/c-\psi(t))-\big(b+(2/c-2)a\big)h-o(1)\\
			&\ge a(g\pm z_v)+(2-c)\left[u(\lambda/c-\psi(t))-bh/c\right]-o(1),
		\end{align*}
		where the plus sign is used in red and the minus sign in blue. Indeed $2b-H=1-1/n-m_v/(2n)\pm z_v$, and $m_v/n\le\lambda+o(1)$. For the remaining terms, use $u\le a\le b$, $\psi(t)\le\lambda/c+o(1)$ and $b+(2/c-2)a\le (2-c)b/c$. In particular, replacing $a$ by $u$ in the second term costs at most $o(1)$, even when $\lambda/c-\psi(t)$ is negative.
		
		To control the negative term involving $h$, we integrate over thresholds from zero to
		\[
		T=\frac{c(u-s)_+}{\max\{1/2,b\}} .
		\]
		At $t=0$ we have $a=u$ and $h=0$, so $cu\le\lambda+o(1)$. Hence $T\le2(\lambda-cs)+o(1)<2/3$ and $bT\le\lambda-cs+o(1)<1/3$ for all large $n$. To estimate the integral of $h$, write $s_j=d_{vj}$ on the neighbors of color $i$. Then
		\begin{align*}
			\int_0^T h\,dt
			&=\frac1n\sum_{s_j\le T}s_j(T-s_j)
			\le\frac Tn\sum_{s_j\le T}s_j(1-s_j/c)\\
			&= T\int_0^T (\psi(T)-\psi(t))\,dt
			\le T\int_0^T(\lambda/c-\psi(t))\,dt+o(1).
		\end{align*}
		Here $T\le c$, and the identity follows by integrating $\psi(T)-\psi(t)=n^{-1}\sum_{t<s_j\le T}(1-s_j/c)$. When $T>0$ we have $bT/c\le u-s$. Thus the integrated bracket is at least $s\int_0^T(\lambda/c-\psi(t))\,dt-o(1)$. Since $(2-c)s=g$ and $a-\psi(t)=h/c\ge0$, we obtain
		\begin{equation}\label{eq:variable}
			2\int_0^T E(t)\,dt
			\ge \frac{g\lambda}c T\ \pm z_v\int_0^T a\,dt-o(1).
		\end{equation}
		This holds trivially for $T=0$.
		
		\smallskip\noindent \emph{Summing the neighborhoods.} Let $f=0.4443$. At least $(f-o(1))n^2$ ordered pairs have weight one. Indeed, in optimal fractional partitions of the two colors let $m$ be the sum of the coefficients of the two-vertex cliques. Counting edge incidences gives $\binom n2\ge m+3(n^2s_n-m)$. A two-vertex clique with positive coefficient must have dual weight one by complementary slackness, and its coefficient is at most one. Hence the number of ordered pairs of weight one divided by $n^2$ is at least $2m/n^2$, which is at least $3\sigma-1/2-o(1)\ge f-o(1)$.
		
		Writing the color as a subscript, the two thresholds at a vertex $v$ satisfy
		\[
		T_R+T_B\ge 2c(u_R+u_B-2s)-\frac23|r_v|/n.
		\]
		Indeed $\max\{1,2b\}T=2c(u-s)_+$. At most one color has $2b>1$, and in that color $(2b-1)T\le 2|r_v|/(3n)$. Also the two integrals of $a$ at $v$ lie in $[0,1/3]$ since each is at most $bT$. Their difference in absolute value is at most $1/3$. Thus the mean loss from the terms involving $z_v$ is at most $\sqrt V/3$.
		
		On the left of \eqref{eq:variable} each induced path contributes for an interval of length at most $|y_e-y_f|$, since $T<8/3$. There are at most $n^3/8$ induced paths in the two colors together. Indeed every two-colored triangle contributes two to $\sum_v d_v^R d_v^B$, which is at most $n^3/4$. Thus, by Cauchy--Schwarz, the left side of \eqref{eq:variable} summed over the colors and averaged over $v$ is at most
		\[
		\frac2{n^3}\sum_{i\in\{R,B\}}
		\sum_{\{e,f\}\in\mathcal P(F_i)} |y_e-y_f|
		\le\frac2{n^3}\sqrt{\frac{n^3}8\, n^3 J}=\sqrt{J/2}.
		\]
		Using $n^{-2}\sum_v|r_v|\le\sqrt U$ in the bound for $T_R+T_B$ now gives
		\[
		\sqrt{J/2}+\frac{2g\lambda}{3c}\sqrt U+\frac13\sqrt V
		\ge 2g\lambda(f-2s)-o(1)>0.0112
		\]
		for large $n$. Since $2g\lambda/(3c)<0.011$, another application of Cauchy--Schwarz yields
		\[
		\frac U{100}+\frac34 V+\frac R2J
		\ge\frac{0.0112^2}{1/R+100(0.011)^2+4/27}
		>\frac{117}{10^6}
		\]
		for all large $n$. This contradicts \eqref{eq:spend}, completing the proof.
	\end{proof}
	
	\section{Concluding remarks}
	
	In the pentagon construction, the five part sizes determine the sum of the signed lower bounds, while the number of edges in the core determines how this sum is divided between the two colors. For all sufficiently large $n$, the two signed bounds give the exact partition numbers of every pentagon with the part sizes in \eqref{eq:rounded-sizes}. A core with about half of its possible edges then gives a graph for which each partition number is $(1/7+o(1))n^2$.
	
	How close to $1/2$ must the edge density be if the product is large? Put $\alpha=\sqrt7/3$. For any sequence $G_n$ of graphs of order $n$ with $\cp(G_n)\cp(\overline{G_n})/n^4\ge1/49-o(1)$, we have
	\begin{equation}\label{eq:edge-density}
		\limsup_{n\to\infty}
		\left|\frac{e(G_n)}{\binom n2}-\frac12\right|
		\le\frac{1+\alpha-\sqrt{(1-\alpha)^2+64\alpha/49}}{4\alpha}
		<0.2274 .
	\end{equation}
	Indeed, by Corollary~\ref{cor:extreme-density} in the appendix, with $\Delta=(e(G_n)-e(\overline{G_n}))/n^2$, we have $(1-2|\Delta|)(1-2\alpha|\Delta|)\ge16/49-o(1)$. The left side decreases as $|\Delta|$ increases from zero to $1/2$. Solving the quadratic and using $|\Delta|=(1-1/n)|e(G_n)/\binom n2-1/2|$ gives the bound. The decimal comparison follows by substituting $0.2274$ for $|\Delta|$ and using $\alpha>0.8819$.
	
	In particular, \eqref{eq:edge-density} holds for any sequence whose normalized product tends to $\pi$. Must the edge density of such a sequence tend to $1/2$?
	
	\subsection{The values of the two limits}
	Does the pentagon give the correct value $\pi=1/49$ for the product? Does it also give the correct value $\sigma=2/7$ for the sum? An affirmative answer to the second question would settle the first, since $1/49\le\pi\le\sigma^2/4$. The reverse implication is less clear. A graph maximizing the sum might have very different partition numbers in the two colors.
	
	There is a limitation to the quadratic estimate \eqref{eq:joint}. Use the notation of Corollary~\ref{cor:density}, and put $s=a+b$. For $G=T_{3t}(Q)$ with $|V(Q)|=2t$, the two colors have equally many edges outside the core. Theorem~\ref{thm:exact-main} gives
	\[
	s=\frac27+o(1),\qquad d=-2\Delta .
	\]
	In particular, for $Q=K_{2t}$ we have $\Delta\to1/98$. The two squared differences in \eqref{eq:joint} then have positive limits. Thus replacing $\gamma$ by $2/7$ in that inequality is impossible, even for this family of graphs.
	
	The combination $d+2\Delta$ vanishes for every core in this family. It also occurs naturally in our bound. Indeed, writing it as $\tfrac32(d+\Delta)-\tfrac12(d-\Delta)$ and applying Cauchy--Schwarz gives
	\[
	(d+2\Delta)^2\le
	\frac{409}{84}\left((d+\Delta)^2+\frac{21}{220}(d-\Delta)^2\right).
	\]
	Since $84/(409(1+2\gamma))>1/8$, \eqref{eq:joint} yields
	\[
	s+\tfrac18(d+2\Delta)^2\le\gamma+o(1).
	\]
	Is there a constant $c>0$ such that every graph satisfies
	\[
	s+c(d+2\Delta)^2\le\frac27+o(1)
	\]
	uniformly as $n\to\infty$? This would give both proposed limits. It would also settle the density question above, since a normalized product tending to $1/49$ would then force $s\to2/7$, $d\to0$ and hence $\Delta\to0$. For colorings that differ on at most $10^{-14}n^2$ edges from a pentagon with part sizes as in \eqref{eq:rounded-sizes},~\cite[Corollary~3.3]{WeightsPaper} gives the stronger estimate
	\[
	s+10^{-8}|d+2\Delta|\le 2/7+o(1).
	\]
	
	There is also a finite question. Is $S(n)=L(n)$ for all sufficiently large $n$? An affirmative answer would determine the product to within one. Indeed, Theorem~\ref{thm:lower-main}, the inequality $P(n)\le S(n)^2/4$ and the integrality of $P(n)$ would give
	\[
	\frac{L(n)^2}{4}-1\le P(n)\le\left\lfloor\frac{L(n)^2}{4}\right\rfloor.
	\]
	For odd $L(n)$ the two bounds would force $P(n)=\lfloor L(n)^2/4\rfloor$.
	
	\subsection{How large must the cliques be?}
	
	The balanced complete bipartite graph from the introduction shows why the proposed upper bound for the sum fails if we replace $\cp$ by $q_4$. Let $G=K_{n/2,n/2}$ with $n\ge8$ even. Each edge of $G$ stands alone, while $\overline G$ consists of two disjoint cliques. In a fractional partition of $\overline G$ into cliques of order at most four, each unit of weight covers at most six edges. Assigning weight $1/\binom{n/2-2}{2}$ to every copy of $K_4$ attains this bound. Hence
	\[
	q_4(G)+q_4(\overline G)
	=\frac{n^2}{4}+\frac{2\binom{n/2}{2}}{6}
	=\left(\frac7{24}+o(1)\right)n^2.
	\]
	The coefficient $7/24$ is strictly larger than $2/7$.
	
	For a fixed $r\ge5$, write
	\[
	S_r^*(n)=\max_{|V(G)|=n}\bigl(q_r(G)+q_r(\overline G)\bigr).
	\]
	Is there a fixed $r$ for which $S_r^*(n)=(2/7+o(1))n^2$? Theorem~\ref{thm:transfer} would then imply $\sigma=2/7$. The distinction between fixed and growing $r$ matters here. By \eqref{eq:cutoff} and \eqref{eq:unrestricted-transfer}, for every $r=r(n)$ tending to infinity we already have $S_r^*(n)=S(n)+o(n^2)$. The question is whether a single bound on the clique order suffices.
	
	\appendix
	\section{A bound in one color}\label{app:dense}
	
	We prove the estimate used in Lemma~\ref{lem:field}. The parameter $c$ measures the cost we assign to a missing edge. Only $c=1$ is needed for Theorem~\ref{thm:limits}, but the same argument gives a sharp bound for a range of costs.
	
	\begin{theorem}\label{thm:dense-signed}
		Let $\sqrt7/3\le c\le1$ and let $F$ be any graph of order $n$. Take any feasible dual weights for $q(F)$ and extend the symmetric weight matrix $W$ by assigning weight $-c$ to the nonedges and the diagonal entries. For every probability vector $u$ on $V(F)$,
		\[
		u^{\mathsf T}Wu\le\frac1{c+5/3}-\frac13 .
		\]
		In particular,
		\begin{equation}\label{eq:dense-signed}
			q(F)\le c\,e(\overline F)
			+\frac{n^2}2\left(\frac1{c+5/3}-\frac13\right)+\frac{cn}2 .
		\end{equation}
		The coefficient of $n^2$ is best possible for every $c$ in this range. The same bound holds for $\cp(F)$ with an additional $o(n^2)$ term, uniformly in $F$ and $c$.
	\end{theorem}
	\begin{proof}
		Put $h=1-c$, $a=1/(c+5/3)$ and $b=a-1/3$. We will use
		\[
		0\le h<1/8,\qquad b\ge h/2,\qquad b\ge 1/24+9h/64.
		\]
		The middle inequality is equivalent to $9c^2\ge7$. The last is the tangent bound for $1/(8/3-h)$ at $h=0$.
		
		Write $W=(w_{ij})$. Maximize $u^{\mathsf T}Wu$ on probability vectors $u$, choosing a maximizer of minimum support. Its support induces a clique. Indeed, for nonadjacent $i,j$ the objective is affine as $u_i,u_j$ vary with fixed sum, so an endpoint does at least as well. Restrict to the support, denote the maximum by $\lambda$, and observe that every entry of $Wu$ equals $\lambda$ by first-order optimality.
		
		We show that $\lambda\le b$. Assume to the contrary that $\lambda>b$. Let $0$ index a largest entry $p=u_0$, and put $M=1-p$. Since $h/2<\lambda\le1-(1+c)p$, we have $p<1/2$. Choose a random subset of the support by taking vertex $i$ independently with probability $u_i/p$. Its expected total edge weight is at most one, so
		\[
		\lambda+c\sum_i u_i^2\le 2p^2,
		\qquad p\ge\sqrt{\lambda/(1+h)}>1/\sqrt{27}>3/16 .
		\]
		
		For $i,j\ne0$ write
		\[
		r_i=1-w_{0i},\quad d_{ij}=1-w_{0i}-w_{0j}-w_{ij},\quad
		L=\sum_{i\ne0} u_iw_{0i}=\lambda+cp .
		\]
		For $i\ne j$ we have $d_{ij}\ge0$ by the triangle constraints. To bound $d_{ii}$, average the expression $1-w_{0i}-w_{0j}-w_{ij}$ over all $j$, including $0$ and $i$. The average is $r_i-2\lambda$. At $j=0,i$ the expression equals $2r_i-h$. It follows that
		\[
		(1-2p-2u_i)r_i\ge2\lambda-h(p+u_i)>h(1-p-u_i)\ge0 .
		\]
		Thus $r_i>h$ and $d_{ii}=2r_i-h>0$. Sums below omit index $0$. We have
		\begin{align*}
			B&=\sum_{i,j}u_i u_j w_{ij}=\lambda(1-2p)-cp^2,\\
			R&=\sum_i u_i r_i=1-(1+c)p-\lambda,\\
			D&=\sum_{i,j}u_i u_j d_{ij}=M^2-2ML-B
			=M^2-c(2p-3p^2)-\lambda(3-4p).
		\end{align*}
		
		For $k=2,3,4$ choose $k$ indices independently with replacement, using probabilities $u_i/M$ for $i\ne 0$. Let $Y_k$ count the total edge weight on vertex $0$ and the $k$ sampled positions. Every pair of equal indices contributes $-c$. We claim that
		\begin{equation}\label{eq:dense-k}
			\mathbb E Y_k=\frac{kL}{M}+\binom{k}{2}\frac{B}{M^2}\le1.
		\end{equation}
		For distinct indices this is a clique constraint, and the case $k=2$ also follows from $d_{ii}\ge0$. For $k=3,4$ we bound the contribution of repetitions to $M^k\mathbb E(Y_k-1)$, weighting each ordered tuple by the product of its $u_i$'s. Write $C=\sum_i u_i^2$.
		
		For $k=3$, a tuple $(i,i,j)$ has excess $Y_3-1=h-w_{0j}-2d_{ij}$. Sum this expression for the three possible positions of the repeated pair. An all-equal tuple is counted three times and has excess $-1-3r_i+3h$. Thus
		\begin{align*}
			M^3\mathbb E(Y_3-1)
			&\le 3(hM-L)C-6\sum_{i,j}u_i^2u_j d_{ij}
			+2\sum_i u_i^3(1+3r_i-3h)\\
			&\le (3h-3\lambda-p)C\le 0.
		\end{align*}
		Indeed the diagonal terms $d_{ii}=2r_i-h$ in the double sum reduce the last two terms together to at most $\sum_i u_i^3(2-6r_i)\le2pC$. The final inequality uses $\lambda>h/2$ and $p>3/16>3h/2$.
		
		For $k=4$, give each pair of equal positions the term $-c+d_{jk}$, where $j,k$ are the other two indices. If exactly one pair repeats, say the tuple is $(i,i,j,k)$, then $Y_4-1\le-c+d_{jk}$. Indeed, twice the weight on $0,i,j,k$, less the weight on $0,j,k$ and less $c$ for the repeated pair, equals $Y_4$. When there are further repetitions the table gives the difference between $Y_4-1$ and the sum of the terms, with $i\ne j$.
		\[
		\begin{array}{c|c}
			\text{tuple up to order}&\text{difference}\\ \hline
			(i,i,j,j)&-1-4d_{ij}+2h\\
			(i,i,i,j)&2r_j-6d_{ij}\\
			(i,i,i,i)&3-16r_i+6h
		\end{array}
		\]
		These identities follow by substituting $w_{ij}=-1+r_i+r_j-d_{ij}$. Summing over the six possible pairs and using $r_i>h$ gives
		\begin{align*}
			M^4\mathbb E(Y_4-1)
			&\le6C(D-cM^2)+8R\sum_i u_i^3+3\sum_i u_i^4\\
			&\le C\bigl(-4p+5p^2+h(6-4p^2)-\lambda(18-16p)\bigr)\\
			&\le C\bigl(p(5p-4)+h(-3+8p-4p^2)\bigr)\le0 ,
		\end{align*}
		where the second line uses $\sum_i u_i^3\le pC$, $\sum_i u_i^4\le p^2 C$ and $R\ge0$. The final line follows from $\lambda> h/2$ and $p<1/2$. This proves \eqref{eq:dense-k}.
		
		Writing $m=\binom{k}{2}$ and substituting for $L,B$ gives
		\[
		\lambda\le F_k(p)=
		\frac{(1-p)^2-c(kp(1-p)-mp^2)}
		{k(1-p)+m(1-2p)} .
		\]
		On any subinterval of $[0,1/2]$, to prove $F_k(p)\le b$ it suffices to check both endpoints. Indeed, after clearing the positive denominator the left side minus the right is convex. The following table gives the values needed.
		\[
		\begin{array}{c|c|c|c}
			k&\text{interval}&\text{left endpoint value}&\text{right endpoint value}\\ \hline
			4&[1/6,2/7]&(11+14h)/264&(9+16h)/266\\
			3&[2/7,a]&(7+18h)/168& b\\
			2&[a,1/2]&b&h/4
		\end{array}
		\]
		Each value is at most $b$ by the bounds at the start of the proof. These intervals cover all possible $p$, a contradiction. With optimal dual weights and the uniform probability vector on the original vertex set we have
		\[
		n^2 u^{\mathsf T}Wu=2q(F)-2c\,e(\overline F)-cn .
		\]
		Thus the bound on the quadratic form gives \eqref{eq:dense-signed}. The asymptotic statement follows by \eqref{eq:unrestricted-transfer}.
		
		For sharpness take an independent set of size $\lfloor an\rfloor$ and a clique on the remaining vertices with all edges between them. Assign weight $2/3$ between the sets and $-1/3$ in the clique. A clique with one vertex of the independent set and $t$ other vertices has weight $2t/3-\binom{t}{2}/3\le1$. These feasible weights give
		\[
		q(F)-c\,e(\overline F)\ge
		\frac{n^2}2\left(2a-\frac13-(c+5/3)a^2\right)+O(n)
		=\frac{bn^2}2+O(n).
		\]
	\end{proof}

	Theorem~\ref{thm:dense-signed} gives another estimate for complementary graphs when the two colors have very different edge densities.
	
	\begin{corollary}\label{cor:extreme-density}
		Use $a,b,\Delta,d$ as in Corollary~\ref{cor:density} and put $\alpha=\sqrt7/3$. Uniformly over all graphs $G$ of order $n$,
		\begin{align*}
			a+b&\le\frac12-\frac{1+\alpha}{2}|\Delta|+o(1),\\
			ab&\le\frac{(1-2|\Delta|)(1-2\alpha|\Delta|)}{16}+o(1).
		\end{align*}
		In particular, if $e(G)/\binom n2$ is outside $(0.27,0.73)$, then $a+b+10^{-3}|d+2\Delta|\le2/7+o(1)$.
	\end{corollary}
	\begin{proof}
		Suppose $G$ is the denser color. The other color has $b\le e(\overline G)/n^2=1/4-|\Delta|/2-1/(4n)$. At $c=\alpha$ the expression in parentheses in \eqref{eq:dense-signed} equals $(1-\alpha)/2$, so $a\le1/4-\alpha|\Delta|/2+o(1)$. Adding and multiplying the bounds gives the two inequalities. In the stated density range we have $|\Delta|\ge0.23(1-1/n)$ and $|d+2\Delta|\le3/2$. Now $1/2-0.23(1+\alpha)/2+0.0015<2/7$.
	\end{proof}
	
	\makeatletter \let\@biblabel\@defaultbiblabelstyle \makeatother
	
\end{document}